\documentclass[12pt,a4paper]{amsart}
\usepackage{amsmath,amscd,amssymb,amsthm,array}
\usepackage{bbm}
\usepackage[normalem]{ulem}

\usepackage{longtable}
\usepackage{array}
\usepackage{booktabs}
\usepackage{ragged2e}

\newcolumntype{Y}{>{\RaggedRight\arraybackslash}p{\dimexpr(\textwidth-3.1cm-8\tabcolsep)/2\relax}}
\newcolumntype{C}[1]{>{\Centering\arraybackslash}p{#1}}

\usepackage{mathtools}
\usepackage{multirow}
\usepackage{mathrsfs}

\usepackage{hyperref}

\usepackage{comments}
\newComments\DL{D}{red}
\newComments\Bj{Bj}{red}
\newComments\IS{IS}{magenta}
\newComments\AO{AO}{blue}

\usepackage{DLdef1}
\providecommand{\headspaces}{\spaceskip=.33em plus .05em minus .1em \xspaceskip=.5em plus .05em}
\makeatletter
\def\subsection{\@startsection{subsection}{2}{0pt}{-1ex \@plus -.4ex \@minus -.2ex}%
  {-.7em plus -.3em}{\normalfont\normalsize\bfseries\boldmath\headspaces}}
\def\subsubsection{\@startsection{subsubsection}{3}{0pt}{-1ex \@plus -.4ex \@minus -.2ex}%
  {-.7em plus -.3em}{\normalfont\normalsize\bfseries\boldmath\headspaces}}
\def\paragraph{\@startsection{paragraph}{3}{0pt}{-1ex \@plus -.4ex \@minus -.2ex}%
  {-.7em plus -.3em}{\normalfont\normalsize\bfseries\boldmath\headspaces}}
\makeatother
\makeatletter
\theoremstyle{thm}
\@ifundefined{Theorem}{}{}
\@ifundefined{Statement}{}{}
\@ifundefined{Corollary}{}{}
\@ifundefined{Lemma}{}{}
\@ifundefined{Question}{}{}
\theoremstyle{definition}
\@ifundefined{Remark}{}{}
\makeatother

\renewcommand {\ssbegin}[2][*]
 {\refstepcounter{subsection}%
\if#1*
\addcontentsline{toc}{subsection}{\thesubsection.\hskip 1pc #2}%
\else
\addcontentsline{toc}{subsection}{\thesubsection.\hskip 1pc #2. #1}%
\fi
 \def \secno {\gdef \secno {}{\ssecfont
\thesubsection.\hskip 2ex}%
 }%
 \begin{#2}}

\renewcommand {\sssbegin}[2][*]
 {\refstepcounter{subsubsection}
\if#1*
\addcontentsline{toc}{subsubsection}{\thesubsubsection.\hskip 1pc #2}%
\else
\addcontentsline{toc}{subsubsection}{\thesubsubsection.\hskip 1pc #2. #1}
\fi
 \def \secno {\gdef \secno {}{\ssecfont \thesubsubsection.\hskip 2ex}%
 }%
 \begin{#2}}

\renewcommand {\parbegin}[2][*]
 {\refstepcounter{paragraph}
\if#1*
\addcontentsline{toc}{paragraph}{\theparagraph.\hskip 1pc #2}%
\else
\addcontentsline{toc}{paragraph}{\theparagraph.\hskip 1pc #2. #1}
\fi
 \def \secno {\gdef \secno {}{\ssecfont \theparagraph.\hskip 2ex}%
 }%
 \begin{#2}}

\title[Cohomology of the Lie superalgebra of pericontact vector fields]{Cohomology of the Lie superalgebra of pericontact vector fields relative to its periplectic subalgebra, with coefficients in differential operators}

\author{Sofiane Bouarroudj} 
\address{Division of Science and Mathematics,
New York University Abu Dhabi,
Po Box 129188, United Arab Emirates; sofiane.bouarroudj@nyu.edu}


 \makeatletter
\@namedef{subjclassname@2020}{\textup{2020} Mathematics Subject Classification}
\makeatother


\begin{document}
\maketitle
\begin{abstract}
We compute the first cohomology of the Lie superalgebra of pericontact vector fields on $(1\vert 2)$-dimensional supermanifold with an odd ``time'' relative its periplectic subalgebra $\mathfrak{pe}(2)$ of linear transformations with coefficients in the modules of
differential operators between spaces of weighted densities. 

We prove that every relative $1$-cocycle is given by a differential operator
in its argument. In similar computations, this is usually assumed; here it is
a theorem, so the differentiable cohomology coincides with the full one. The
usual locality argument does not apply to polynomial vector fields; our proof
uses only the grading and the $\mathfrak{pe}(2)$-equivariance of the cocycle.

\end{abstract}
\section{Introduction} 
The cohomology of infinite-dimensional Lie algebras of vector fields goes back
to Gelfand and Fuchs \cite{GelfandFuchs1968}. We are interested in the cohomology
with coefficients in modules of differential operators and in its relative
version with respect to a distinguished finite-dimensional subalgebra.

Let $\mathcal{F}_\lambda$ be the space of tensor densities of
weight~$\lambda$ on the line, i.e., of expressions $\varphi(x)\,dx^{\lambda}$,
and let $\mathcal{D}_{\lambda,\mu}:=\mathrm{Diff}(\mathcal{F}_\lambda,
\mathcal{F}_\mu)$ be the space of differential operators
from $\mathcal{F}_\lambda$ to $\mathcal{F}_\mu$. For the Lie algebra of
polynomial vector fields on the line, the cohomology with coefficients in the
modules $\mathrm{Hom}(\mathcal{F}_\lambda,\mathcal{F}_\mu)$, which describes
the extensions of the modules of tensor densities, was computed by Feigin and
Fuchs \cite{FF}. Ovsienko and the author \cite{BouarroudjOvsienko1998} computed the first
differentiable cohomology of $\mathrm{Diff}(S^1)$ with coefficients
in $\mathcal{D}_{\lambda,\mu}$, relative to the M\"obius
subgroup $PSL(2,\mathbb{R})$; the nontrivial cocycles they found generalize
the Schwarzian derivative. Infinitesimally, this is the cohomology
$\mathrm{H}^1_{\mathrm{diff}}\bigl(\mathrm{Vect}(S^1),\mathfrak{sl}(2);
\mathcal{D}_{\lambda,\mu}\bigr)$. The case of bilinear differential operators was
considered in~\cite{Bouarroudj2005}. For an arbitrary manifold~$M$, the first cohomology of $\mathrm{Vect}(M)$ with coefficients in differential operators was computed by Lecomte and Ovsienko~\cite{LOv}; in \cite{Bouarroudj2006}, multidimensional projective and conformal analogs of
the Schwarzian derivative were introduced, and the cohomology relative
to $\mathfrak{sl}(n+1,\mathbb{R})$ was computed. For the contact Lie
superalgebra $\mathfrak{k}(1|1)$, the first cohomology with coefficients in
linear differential operators on weighted densities, and
its $\mathfrak{osp}(1|2)$-relative version, were computed in \cite{BasdouriEtAl2009}.

Here, we consider the next case in the series of embeddings
\[
\mathfrak{sl}(2)\subset \mathfrak{vect}(1),\qquad
\mathfrak{osp}(1|2)\subset \mathfrak{k}(1|1),\qquad
\mathfrak{pe}(2)\subset \mathfrak{m}(1),
\]
all algebras being polynomial and considered over~$\mathbb{C}$.

A.~Weil suggested to call the Lie superalgebra preserving the non-degenerated \textbf{odd} bilinear form \textit{periplectic}, see \cite{Lo}. Accordingly, the Lie superalgebra $\mathfrak{m}(n)$ preserving the distribution singled out by the form $\alpha_0=d\tau+\sum(\xi_i\,dq_i+q_i\,d\xi_i)$ with odd ``time''~$\tau$
on the $(n|n+1)$-dimensional superspace is called \emph{pericontact}. Its
bracket is related to the Schouten--Buttin antibracket, on which the
Batalin--Vilkovisky quantization of gauge theories is based. 

The superdimension $(1|2)$ is exceptional: only in this superdimension the weight of the module of
weighted densities is a pair of numbers. Denote the space of weighted densities and the space of differential operators between such spaces as follows
\[
\mathcal{F}_{\lambda,\nu}:=\mathbb{C}[q\,|\,\xi,\tau]\,
\alpha_0^{\lambda}\,\mathrm{vol}^{\nu},
\qquad
\mathcal{D}^{\mu,\omega}_{\lambda,\nu}:=
\mathrm{Diff}\bigl(\mathcal{F}_{\lambda,\nu},\mathcal{F}_{\mu,\omega}\bigr),
\]
where $\mathrm{vol}$ is the volume element with coefficient 1; for the action
of $\mathfrak{m}(1)$, see Section~\ref{prel}. We compute
\[
\mathrm{H}^1\bigl(\mathfrak{m}(1),\mathfrak{pe}(2);
\mathcal{D}^{\mu,\omega}_{\lambda,\nu}\bigr)
\quad\text{for all }\lambda,\nu,\mu,\omega\in\mathbb{C}.
\]
By Subsection~3.1, this space classifies the extensions
$0\to\mathcal{F}_{\mu,\omega}\to E\to\mathcal{F}_{\lambda,\nu}\to 0$
of $\mathfrak{m}(1)$-modules that split over $\mathfrak{pe}(2)$.
Kornyak \cite{Kornyak2000} computed, with the aid of computer, the cohomology
of $\mathfrak{m}(1)$ with trivial coefficients in a bounded range of degrees;
that cohomology describes $\mathfrak{m}(1)$ itself (e.g., its central
extensions), not its modules. 

Our results are as follows.

1) Every relative $1$-cocycle~$C$ is differential in its argument
(Theorem~\ref{T:diff}). A~priori, each value $C(M_f)$ is a differential operator
on densities, but $C$ is only linear in the generating function~$f$. In the
smooth setting, differentiability follows from a Peetre-type locality
argument, which does not apply to polynomial generating functions. We replace
it with an algebraic one: the $\mathfrak{pe}(2)$-equivariance bounds the order
of $C(M_f)$ uniformly in~$f$ and yields first-order difference equations for
the coefficients, whose solutions are polynomial in the degree of~$f$. Therefore, 
\[
\mathrm{H}^1\bigl(\mathfrak{m}(1),\mathfrak{pe}(2);
\mathcal{D}^{\mu,\omega}_{\lambda,\nu}\bigr)
=\mathrm{H}^1_{\mathrm{diff}}\bigl(\mathfrak{m}(1),\mathfrak{pe}(2);
\mathcal{D}^{\mu,\omega}_{\lambda,\nu}\bigr).
\]

2) Consequently, the cocycles are $\mathfrak{pe}(2)$-invariant bilinear
differential operators. Using their classification \cite{BLLS}, we select those
that vanish on $\mathfrak{pe}(2)$ and satisfy the cocycle condition, and
describe the coboundaries, which come from the invariant unary (Bol-type)
operators. The answer is Theorem~\ref{T:main}: the nonzero even components of the
cohomology are one-dimensional; so are the odd ones, except for two
quadruples of weights, where they are two-dimensional. Representatives of
all classes are listed in the table of Theorem \ref{T:main}. 
\section{Preliminaries} \label{prel}
For the basics on Lie superalgebras and supermanifolds, see \cite{Lo, SoS}.
All (super)spaces are over~$\mathbb{C}$; the elements are assumed homogeneous
with respect to parity~$p$ whenever $p$ enters a formula.




 We denote by
$\mathbb{C}[u\mid v]
:=
\mathbb{C}[u]
\otimes
\Lambda(v)
$
the polynomial superalgebra in the even indeterminates~%
$u:=(u_1,\ldots,u_n)$ and the odd indeterminates~%
$v:=(v_1,\ldots,v_m)$.

The general vectorial Lie superalgebra is defined as~$\mathfrak{vect}(n|m):=\mathfrak{der}\, \mathbb{C}[u \mid v ]$ with the supercommutator as the bracket.


  \subsection{The pericontact Lie superalgebra $\mathfrak m(1)$} \label{pericontact}
We work on the superspace~$\mathbb{C}^{n\mid n+1}$ with coordinates
$$
(q_1,\ldots,q_n;\xi_1,\ldots,\xi_n,\tau),
\qquad
p(q_i)=\bar 0,\qquad
p(\xi_i)=p(\tau)=\bar 1.
$$
The superspace~$\mathbb{C}^{n\mid n+1}$ is endowed with the pericontact~$1$-form
$$
\alpha_0
=
d\tau+\sum_{1\leq i\leq n}
\bigl(\xi_i\,dq_i+q_i\,d\xi_i\bigr).
$$
The corresponding pericontact distribution is determined by the Pfaff equation
$$
\alpha_0(X)=0 
\qquad\text{for every
$X\in\mathfrak{vect}(n\mid n+1)$},
$$
The Lie superalgebra preserving this distribution is the \textit{pericontact} Lie superalgebra
$$
\mathfrak m(n)
:=
\left\{
M\in\mathfrak{vect}(n\mid n+1)
\;\middle|\;
L_M\alpha_0=f_M\alpha_0
\text{ for some }f_M \in \mathbb{C}[q_1,\ldots,q_n\mid \xi_1,\ldots,\xi_n,\tau]
\right\}.
$$
It was introduced in \cite{Ln}; in \cite{Kac2002}, it is
denoted $KO(n|n+1)$.


It is convenient to describe the elements of \(\mathfrak{m}(1)\) in terms of generating functions. For a homogeneous generating function~%
$f\in\mathbb{C}[q\mid\xi,\tau]$, 
the associated pericontact vector field is given by
$$
M_f
:=
(2-E)(f)\partial_\tau
-
\operatorname{Le}_f
-
(-1)^{p(f)}\partial_\tau(f)\,E,
$$
where
$$
E:=q\partial_q+\xi\partial_\xi,
\qquad
\operatorname{Le}_f
:=
\nfrac{\partial f}{\partial q}\partial_\xi
+
(-1)^{p(f)}
\nfrac{\partial f}{\partial\xi}\partial_q.
$$
To the (super)commutators~$[M_f , M_g]$ there corresponds the pericontact bracket of the generating functions:
\[
[M_f, M_g] = M_{\{f,g\}},
\]
where 
\begin{equation}
    \label{odd-poisson}
\{f,g\}:= (2-E)(f)\nfrac{\partial g }{\partial \tau}+(-1)^{p(f)}\nfrac{\partial f}{\partial \tau}(2-E)(g)-\nfrac{\partial f}{\partial q}\nfrac{\partial g}{\partial \xi}+(-1)^{p(f)} \nfrac{\partial f}{\partial \xi}\nfrac{\partial g}{\partial q}. 
\end{equation}
Recall that the pericontact bracket is odd. That is, $p(\{f,g\})= p(f)+p(g)+\bar 1$. 

The Lie superalgebra~$\mathfrak{m}(1)$ has a natural~$\mathbb{Z}$-grading of depth 2 given as follows: 
\[
\mathrm{deg}(\tau)=2, \quad \mathrm{deg}(q)=\mathrm{deg}(\xi)=1; \quad \mathrm{deg}(M_f)=\mathrm{deg}(f)-2.
\]
  \subsection{The Lie superalgebra $\mathfrak{pe}(2)$}
Let~\(V^{n|n}\) be superspace endowed with a nondegenerate odd anti-symmetric bilinear form whose matrix, with respect to a suitable homogeneous basis, is 
\[
\begin{pmatrix}
0&I_n\\
I_n&0
\end{pmatrix}.
\]
The \textit{periplectic Lie superalgebra} \(\mathfrak{pe}^a(n)\) is the Lie subsuperalgebra of~\(\mathfrak{gl}(V)\simeq\mathfrak{gl}(n|n)\) consisting of all linear transformations preserving this form. With respect to a suitable homogeneous basis of~\(V\), it admits the matrix realization

$$
\mathfrak{pe}^a(n)
=
\left\{
\begin{pmatrix}
A & B\\
C & -A^{t}
\end{pmatrix}
\in\mathfrak{gl}(n|n)
\;\middle|\;
B=B^{t},\quad C=-C^{t}
\right\},
$$
where~\(A,B,C\in\operatorname{Mat}_{n\times n}(\mathbb{C})\). 

Although~\(\mathfrak{pe}^{a}(n)\) is abstractly isomorphic to the
symmetric realization~\(\mathfrak{pe}^{sy}(n)\), which preserves
a nondegenerate odd symmetric bilinear form, the distinction
between these two realizations is essential for Cartan prolongation.
Indeed, the pericontact Lie superalgebra is obtained from the
anti-periplectic realization as~%
$
\mathfrak m(n)
=
\bigl(\mathfrak{ba}(n),\mathfrak{cpe}^{a}(n)\bigr)_*,
$
where~\(\mathfrak{ba}(n)\) denotes the antibracket analogue of the
Heisenberg algebra. Accordingly, throughout this work we use the
notation~\(\mathfrak{pe}(n)\) for the anti-periplectic realization~%
\(\mathfrak{pe}^{a}(n)\).

The Lie superalgebra~\(\mathfrak{pe}(n)\)  is not simple. Its derived Lie superalgebra~%
$
\mathfrak{spe}(n):=[\mathfrak{pe}(n),\mathfrak{pe}(n)]
$ is called the \textit{special periplectic Lie superalgebra} and is characterized by the additional condition~\(\operatorname{tr}(A)=0\).

In this paper, we are mainly interested in the embedding~%
$
\mathfrak{pe}(2)\subset\mathfrak m(1). 
$
Using Shchepochkina's algorithm (see~\cite{Sche}) we have the following realization 
in terms of vector fields: 
$$
\begin{aligned}
\mathfrak{pe}_{\bar 0}(2)
&=
\operatorname{Span}
\left\{
M_\xi,\,
M_{\tau+q\xi},\,
M_{\tau-q\xi},\,
M_{q\tau}
\right\}
\simeq\mathfrak{gl}(2),& 
\mathfrak{pe}_{\bar 1}(2)
&=
\operatorname{Span}
\left\{
M_1,\,
M_q,\,
M_{q^2},\,
M_{\tau\xi}
\right\}.
\end{aligned}
$$
The second derived algebra~$\mathfrak{pe}^{(2)}(2):=[\mathfrak{spe}(2),\mathfrak{spe}(2)]$ of~$\mathfrak{pe}(2)$ is spanned by  
\[
\begin{aligned}
\mathfrak{pe}^{(2)}(2)_{\bar 0}&=\mathrm{Span} \{ M_{\xi}, M_{\tau+q\xi}, M_{q \tau } \} \simeq\mathfrak{sl}(2),&
\mathfrak{pe}^{(2)}(2)_{\bar 1}&=\mathrm{Span} \{M_1, \; M_q,  \; M_{q^2} \}.
\end{aligned}
\]
A maximal toral subalgebra of~$\mathfrak{pe}(2)$ is spanned by~%
$
H_1:=\nfrac12 M_{\tau+q\xi},
$ and~%
$
H_2:=\nfrac12 M_{\tau-q\xi}.
$

The Lie superalgebra~\(\mathfrak{pe}(2)\) naturally inherits the grading of~\(\mathfrak{m}(1)\). In particular,
\[
\mathfrak{pe}(2)_-
=
\left\langle
M_1,M_q,M_\xi
\right\rangle.
\]

The negative part together with~$M_{q^2}$ and~$M_{\tau\xi}$ does not generate the whole of~$\mathfrak{pe}(2)$, since, in particular, $M_{\tau-q\xi}$ cannot be obtained from these elements. We therefore include this Cartan element as an additional generator. This yields the convenient generating set
$$
\mathfrak{pe}(2)
=
\left\langle
\mathfrak{pe}(2)_-,
M_{\tau-q\xi},
M_{q^2},
M_{\tau\xi}
\right\rangle_{\mathrm{Lie}}.
$$
The remaining Cartan generator is then recovered by taking supercommutators; for instance,
$$
M_{\tau+q\xi}
=
[M_q,M_{\tau\xi}].
$$

  \subsection{Weighted densities and differential operators}
  The Lie superalgebra~$\mathfrak m(1)$ admits two natural
divergence-type functions because it acts on two independent rank-one
geometric objects: the pericontact form~$\alpha_0$ and the volume
element~$\operatorname{vol}$.

Indeed, the Lie derivative of the pericontact form defines the
divergence
\[
L_{M_f}\alpha_0
=
\operatorname{div}_{\tau}(M_f)\,\alpha_0,
\qquad
\operatorname{div}_{\tau}(M_f)
=
2(-1)^{p(f)}\partial_\tau f,
\]
whereas the action on the volume element gives the ordinary
divergence
\[
L_{M_f}\operatorname{vol}
=
\operatorname{div}(M_f)\,\operatorname{vol},
\qquad
\operatorname{div}(M_f)
=
2(-1)^{p(f)}\Delta_m f,
\]
where~$\Delta_m
=
(1-E)\partial_\tau
-
\partial_\xi\partial_q$ is the odd analog of the Laplacian. These two divergence-type functions are independent. Consequently,
one may assign independent weights to~$\alpha_0$ and~%
$\operatorname{vol}$ and consider densities of the form~%
$
\alpha_0^\lambda\operatorname{vol}^{\nu}.
$ This explains naturally why the weighted-density modules over~%
$\mathfrak m(1)$ depend on two parameters:
\[
\mathcal F_{\lambda,\nu}
:=
\mathbb C[q\mid \xi,\tau]\,
\alpha_0^\lambda\operatorname{vol}^{\nu}.
\]
The action of~\(M_f\) on~%
\(\mathcal F_{\lambda,\nu}\) is
\[
L_{M_f}^{\lambda,\nu}
=
M_f
+
2(-1)^{p(f)}
\left(
\lambda\,\partial_\tau f
+
\nu\,\Delta_m f
\right).
\]
For brevity, we identify~$\varphi\alpha_0^\lambda\operatorname{vol}^{\nu}$ with its coefficient~$\varphi$, for every~$\varphi\in\mathbb C[q \mid \xi,\tau]$.
\ssbegin{Lemma}\label{lem:pe2-density-action}
The action of~$\mathfrak{pe}(2)$ on the weighted-density module~%
$\mathcal F_{\lambda,\nu}$ is determined on the generators by
the following Lie derivatives:
\[
\begin{array}{ll}
L_{M_1}^{\lambda,\nu}
=
2\partial_\tau,
&
L_{M_q}^{\lambda,\nu}
=
q\partial_\tau-\partial_\xi,
\\[3mm]

L_{M_\xi}^{\lambda,\nu}
=
\xi\partial_\tau+\partial_q,
&
L_{M_{q^2}}^{\lambda,\nu}
=
-2q\partial_\xi,
\\[3mm]

L_{M_{\tau+q\xi}}^{\lambda,\nu}
=
2\bigl(
\tau\partial_\tau+q\partial_q-\lambda
\bigr),
&
L_{M_{\tau-q\xi}}^{\lambda,\nu}
=
2\bigl(
\tau\partial_\tau+\xi\partial_\xi-\lambda-2\nu
\bigr),
\\[3mm]

L_{M_{\tau\xi}}^{\lambda,\nu}
=
\tau\xi\partial_\tau
+
(\tau-q\xi)\partial_q
+
2\lambda\xi,
&
L_{M_{q\tau}}^{\lambda,\nu}
=
q\tau\partial_\tau
+
q^2\partial_q
+
(q\xi-\tau)\partial_\xi
-
2\lambda q .
\end{array}
\]
\end{Lemma}
\begin{proof}
Each entry is~$L^{\lambda,\nu}_{M_f}=M_f+2(-1)^{p(f)}(\lambda\partial_\tau f+\nu\Delta_m f)$, where the vector field~$M_f$ is computed by its definition in Subsection~\ref{pericontact}. The multiplier vanishes for~$f=1$, $q$, $\xi$, $q^2$; for~$f=\tau+q\xi$, $\tau-q\xi$, $\tau\xi$, $q\tau$, we have~$\partial_\tau f=1$, $1$, $\xi$, $q$ and~$\Delta_m f=0$, $2$, $0$, $0$, respectively.
\end{proof}
The pericontact Lie superalgebra~$\mathfrak m(1)$ can be identified
with the space of generating functions endowed with the density action
of weight~$(1,0)$. Indeed,
\[
\{f,g\}=L_{M_f}^{1,0}(g).
\]
Since the correspondence~%
$
f\mapsto M_f
$ reverses parity~%
$
p(M_f)=p(f)+\bar1 
$ the precise identification of~$\mathfrak m(1)$-modules is~%
$ 
\mathfrak m(1)\simeq \Pi\bigl(\mathcal F_{1,0}\bigr),
$ where~$\Pi$ denotes the parity-reversing functor.

For all~$\lambda,\nu,\mu,\omega\in\mathbb C$, let
$$
\mathcal D_{\lambda,\nu}^{\mu,\omega}
:=
\operatorname{Diff}
\left(
\mathcal F_{\lambda,\nu},
\mathcal F_{\mu,\omega}
\right)
$$
denote the superspace of linear differential operators from~%
$\mathcal F_{\lambda,\nu}$ to~$\mathcal F_{\mu,\omega}$.

The natural~$\mathfrak m(1)$-module structure on~%
$
\mathcal D_{\lambda,\nu}^{\mu,\omega}
$ is induced by the Lie derivative.
For homogeneous~$
P\in 
\mathcal D_{\lambda,\nu}^{\mu,\omega}
,
$ and~$M_f\in\mathfrak m(1),$
we set 
\begin{equation}
    \label{Mf-action}
\mathcal L_{M_f}^{\lambda,\nu;\mu,\omega}(P)
:=
L_{M_f}^{\mu,\omega}\circ P
-
(-1)^{(p(f)+1)p(P)}
P\circ L_{M_f}^{\lambda,\nu}.
\end{equation}
An operator~$P$ is~$\mathfrak{pe}(2)$-invariant if
$$
\mathcal L_{M_f}^{\lambda,\nu;\mu,\omega}(P)=0
\qquad
\text{for all }M_f\in \mathfrak{pe}(2).
$$
By a slight abuse of notation, we sometimes write~$M_f\cdot P$ or $\mathcal L_{M_f}(P)$ for~%
$\mathcal L_{M_f}^{\lambda,\nu;\mu,\omega}(P)$, with the parameters understood
from the context.
\subsection{Differential operators in terms of invariant derivatives}
In the sequel, differential operators will be expressed in terms of
the basic operators
\[
{\cal D}_\xi=\xi\partial_\tau-\partial_q,
\qquad
{\cal D}_q=q\partial_\tau+\partial_\xi,
\qquad
\partial_\tau.
\]
Then
\[
p({\cal D}_\xi)=\bar0,
\qquad
p({\cal D}_q)=p(\partial_\tau)=\bar1,
\]
The operators ${\cal D}_\xi$, ${\cal D}_q$, $\partial_\tau$ supercommute with
$M_1$, $M_q$, $M_\xi$ and satisfy the relations
\begin{equation}\label{relD}
{\cal D}_q^2=\partial_\tau^2=0,\qquad {\cal D}_q\partial_\tau=-\partial_\tau {\cal D}_q,\qquad
[{\cal D}_\xi,\partial_\tau]=0,\qquad {\cal D}_q{\cal D}_\xi-{\cal D}_\xi {\cal D}_q=2\partial_\tau .
\end{equation}
\ssbegin{Lemma}[ \cite{BLS}]\label{LemNormalForm} Every differential operator on~%
\(\mathbb C[q|\xi,\tau]\) with polynomial coefficients admits a unique
expansion
\[
P=
\sum_{\substack{a\geq0\\
\varepsilon,\delta\in\{0,1\}}}
\psi_{a,\varepsilon,\delta}(q,\xi,\tau)\,
{\cal D}_\xi^a{\cal D}_q^\varepsilon \partial_\tau^\delta,
\]
where $\psi_{a,\varepsilon,\delta}\in\mathbb{C}[q\,|\,\xi,\tau]$, and only
finitely many of them are nonzero. In particular, if $P$ is $\mathfrak{pe}(2)$-invariant, then the coefficients are constant. 
\end{Lemma}

For a monomial $P={\cal D}_\xi^{a}{\cal D}_q^{\varepsilon}\partial_\tau^{\delta}$, set
\[
\mathrm{ord}\,P:=a+\varepsilon+\delta,\qquad d(P):=a+\varepsilon+2\delta;
\]
then $[M_\tau,P]=-d(P)\,P$. Let $\mathcal{P}_N$ be the set of
monomials~$P$ with $\mathrm{ord}\,P\leq N$.

\section{Relative cohomology}

This section recalls the first relative cohomology of Lie \textit{superalgebras} and places the problem studied in this paper in its historical and geometric context, see \cite{Fu}. 

\subsection{Lie superalgebra cohomology and the relative complex}\label{SSrelcomplex}
Let $\mathfrak{g}$ be a Lie superalgebra, $\mathfrak{h}\subset\mathfrak{g}$ a
subalgebra, and $V$ a $\mathfrak{g}$-module; for details, see \cite{BGLsigma, Fu}.
We consider super-anti-symmetric cochains. For $v\in V$ and a linear
map $C\colon\mathfrak{g}\to V$, we have
\begin{equation}\label{dC}
\begin{aligned}
(dv)(X)&=(-1)^{p(X)p(v)}X\cdot v,\\
(dC)(X,Y)&=(-1)^{p(X)p(C)}X\cdot C(Y)
-(-1)^{p(Y)(p(C)+p(X))}Y\cdot C(X)-C([X,Y]).
\end{aligned}
\end{equation}
A $1$-cocycle is \emph{relative} if it vanishes on~$\mathfrak{h}$. Let
$Z^1(\mathfrak{g},\mathfrak{h};V)$ be the space of relative $1$-cocycles;
the relative $1$-coboundaries are the cochains $dv$,
where $v\in V^{\mathfrak{h}}$, and
\[
H^1(\mathfrak{g},\mathfrak{h};V):=
Z^1(\mathfrak{g},\mathfrak{h};V)/d\bigl(V^{\mathfrak{h}}\bigr).
\]
For $V=\mathrm{Hom}(N,M)$, this space classifies the extensions
$0\to M\to E\to N\to 0$ of $\mathfrak{g}$-modules that split
over~$\mathfrak{h}$. Since $d$ is even, we consider only homogeneous cocycles.

\ssbegin{Lemma}\label{L:equiv}
Every $C\in Z^1(\mathfrak{g},\mathfrak{h};V)$
is $\mathfrak{h}$-equivariant:
\[
C([Y,X])=(-1)^{p(Y)p(C)}\,Y\cdot C(X)\quad
\text{for all } Y\in\mathfrak{h},\ X\in\mathfrak{g}.
\]
\end{Lemma}
\begin{proof}
Let $Y\in\mathfrak{h}$ and $X\in\mathfrak{g}$. By formula \eqref{dC} applied to
the pair $(Y,X)$, we have
\[
(dC)(Y,X)=(-1)^{p(Y)p(C)}\,Y\cdot C(X)
-(-1)^{p(X)(p(C)+p(Y))}\,X\cdot C(Y)-C([Y,X]).
\]
The left-hand side vanishes, since $C$ is a cocycle, and so does the second
summand on the right, since $C(Y)=0$. Hence,
$C([Y,X])=(-1)^{p(Y)p(C)}\,Y\cdot C(X)$.
\end{proof}
\subsection{The cohomology of the Lie algebra of vector fields}
The cohomology of Lie algebras of vector fields with coefficients in
modules of weighted densities has a long history, beginning with the
work of Gelfand and Fuchs~\cite{GelfandFuchs1968}.  In particular, the extension problem for
weighted densities modules led Feigin and Fuchs~\cite{FF} to study the homology of the Lie algebra of
polynomial vector fields on the line with coefficients in the
module of weighted densities and in certain tensor products
of such modules. 

Let $\mathcal{F}_\lambda$ be the space of tensor densities of weight~$\lambda$
on $\mathbb{RP}^1$, on which $X=f \frac{d}{dx}$ acts
by $\varphi\mapsto f\varphi'+\lambda f'\varphi$, and
let $\mathcal{D}_{\lambda,\mu}:=\mathrm{Diff}(\mathcal{F}_\lambda,
\mathcal{F}_\mu)$. The projective structure singles out the
subalgebra $\mathfrak{sl}(2,\mathbb{R})=\mathrm{Span}(\frac{d}{dx},\,x\frac{d}{dx} ,\,
x^2\frac{d}{dx})$.

Bouarroudj and Ovsienko computed the first differentiable relative
cohomology for this embedding.  We recall their classification in its
corrected form, including the exceptional case~%
\(\mu-\lambda=6\), which was absent from the original statement.

\sssbegin{Theorem}[Bouarroudj--Ovsienko~%
\cite{BouarroudjOvsienko1998}]
\label{thm:BO-relative}
The relative differential cohomology space
\[
\mathrm H^1_{\mathrm{diff}}
\!\left(
\operatorname{Vect}(\mathbb{RP}^{1}),
\mathfrak{sl}(2,\mathbb R);
\mathcal D_{\lambda,\mu}
\right)
\]
is one-dimensional in the following cases:
\[
\begin{array}{ll}
\mu-\lambda=2,
&
\lambda\neq-\dfrac12,
\\[1mm]
\mu-\lambda=3,
&
\lambda\neq-1,
\\[1mm]
\mu-\lambda=4,
&
\lambda\neq-\dfrac32,
\\[1mm]
\multicolumn{2}{l}{(\lambda,\mu)=(-4,1),\ (0,5),\ \left(\nfrac{-5\pm\sqrt{19}}{2},\, 6+\nfrac{-5\pm\sqrt{19}}{2}\right)}
\end{array}
\]
and is trivial otherwise.
\end{Theorem}
For generalizations to
manifolds with a projective structure, see \cite{Bouarroudj2006, LOv}; these computations
were motivated by equivariant quantization, see \cite{DLO, LO}. 
\subsection{The pericontact problem}
We compute $\mathrm{H}^1\bigl(\mathfrak{m}(1),\mathfrak{pe}(2);
\mathcal{D}^{\mu,\omega}_{\lambda,\nu}\bigr)$. To a
cochain $C\colon\mathfrak{m}(1)\to\mathcal{D}^{\mu,\omega}_{\lambda,\nu}$
we assign the bilinear map
\begin{equation}\label{JC}
J_C\colon\mathcal{F}_{1,0}\otimes\mathcal{F}_{\lambda,\nu}\to
\mathcal{F}_{\mu,\omega},\qquad
J_C(f,\varphi):=(-1)^{p(f)}\,C(M_f)(\varphi).
\end{equation}
Since $p(M_f)=p(f)+\bar 1$, we have $p(J_C)=p(C)+\bar 1$. The cochain~$C$ is
called \emph{differentiable} if $J_C$ is a bilinear differential operator.
By definition, $J_C$ is a differential operator in~$\varphi$, whereas in~$f$
it is only assumed to be linear. In Section~\ref{diff} we prove the following.
\sssbegin{Theorem}[Differentiability of the cocycles]\label{T:diff}
Every relative $1$-cocycle $C\in Z^1\bigl(\mathfrak{m}(1),\mathfrak{pe}(2);
\mathcal{D}^{\mu,\omega}_{\lambda,\nu}\bigr)$ is differentiable.
\end{Theorem}

\sssbegin{Corollary}\label{C:inv}
Let $C$ be a relative $1$-cocycle. Then $J:=J_C$ is
a $\mathfrak{pe}(2)$-invariant bilinear differential operator such that
\begin{equation}\label{rel}
J(f,\cdot)=0\quad\text{for all } M_f\in\mathfrak{pe}(2).
\end{equation}
\end{Corollary}
\begin{proof} The operator $J$ is differential by Theorem~\ref{T:diff}, and condition \eqref{rel} means
that $C$ vanishes on $\mathfrak{pe}(2)$. It remains to prove the invariance. 
Let $Y\in\mathfrak{pe}(2)$. We have $[Y,M_f]=M_{L_Y f}$,
where $L_Y$ is the action on $\mathcal{F}_{1,0}$. Substituting
$C(M_f)=(-1)^{p(f)}J(f,\cdot)$ into the formula of Lemma~\ref{L:equiv} we get
\[
L_Y\bigl(J(f,\varphi)\bigr)=(-1)^{p(Y)p(J)}J(L_Yf,\varphi)
+(-1)^{p(Y)(p(J)+p(f))}J(f,L_Y\varphi),
\]
which is the $\mathfrak{pe}(2)$-invariance of~$J$. 
\end{proof}

\sssbegin{Lemma}\label{L:cocycle}
Let $J=J_C$. The condition $dC=0$ is equivalent to the following one:
if $J$ is even \textup{(}i.e., $C$ is odd\textup{)}, then
\begin{equation}\label{coc-even}
\begin{aligned}
0={}&L_{M_f}\bigl(J(g,\varphi)\bigr)
-(-1)^{(p(f)+1)p(g)}J\bigl(g,L_{M_f}\varphi\bigr)
+(-1)^{p(f)p(g)+p(f)+p(g)}L_{M_g}\bigl(J(f,\varphi)\bigr)\\
&-(-1)^{p(g)}J\bigl(f,L_{M_g}\varphi\bigr)-J(\{f,g\},\varphi);
\end{aligned}
\end{equation}
if $J$ is odd \textup{(}i.e., $C$ is even\textup{)}, then
\begin{equation}\label{coc-odd}
\begin{aligned}
0={}&L_{M_f}\bigl(J(g,\varphi)\bigr)
-(-1)^{(p(f)+1)(p(g)+1)}J\bigl(g,L_{M_f}\varphi\bigr)
+(-1)^{p(f)p(g)}L_{M_g}\bigl(J(f,\varphi)\bigr)\\
&+(-1)^{p(f)+p(g)}J\bigl(f,L_{M_g}\varphi\bigr)
+(-1)^{p(f)}J(\{f,g\},\varphi).
\end{aligned}
\end{equation}
\end{Lemma}
\begin{proof}
Substitute $X=M_f$, $Y=M_g$ and $C(M_f)=(-1)^{p(f)}J(f,\cdot)$ into
\eqref{dC}, use $C([M_f,M_g])=(-1)^{p(f)+p(g)+1}J(\{f,g\},\cdot)$, and
multiply by $(-1)^{p(C)(p(f)+1)+p(g)}$. We get
\[
M_f\cdot J(g,\cdot)+(-1)^{p(f)p(g)+p(C)(p(f)+p(g))}M_g\cdot J(f,\cdot)
+(-1)^{p(f)(p(C)+1)+p(C)}J(\{f,g\},\cdot)=0.
\]
It remains to expand the action \eqref{Mf-action}, taking into account
that $p\bigl(J(g,\cdot)\bigr)=p(J)+p(g)$. 
Recall that $p(C)=p(J)+\bar 1$. If $J$ is even, then $p(C)=\bar 1$, and the
identity reads
\[
M_f\cdot J(g,\cdot)+(-1)^{p(f)p(g)+p(f)+p(g)}M_g\cdot J(f,\cdot)
-J(\{f,g\},\cdot)=0.
\]
If $J$ is odd, then $p(C)=\bar 0$, and the identity reads
\[
M_f\cdot J(g,\cdot)+(-1)^{p(f)p(g)}M_g\cdot J(f,\cdot)
+(-1)^{p(f)}J(\{f,g\},\cdot)=0.
\]
Finally, by \eqref{Mf-action}, where $p(M_f)=p(f)+\bar 1$
and $p\bigl(J(g,\cdot)\bigr)=p(J)+p(g)$, we have
\[
\bigl(M_f\cdot J(g,\cdot)\bigr)(\varphi)=L_{M_f}\bigl(J(g,\varphi)\bigr)
-(-1)^{(p(f)+1)(p(J)+p(g))}J\bigl(g,L_{M_f}\varphi\bigr),
\]
and similarly for $M_g\cdot J(f,\cdot)$. Substituting, we get \eqref{coc-even}
and \eqref{coc-odd}. 
\end{proof}

Thus, $\mathrm{H}^1\bigl(\mathfrak{m}(1),\mathfrak{pe}(2);
\mathcal{D}^{\mu,\omega}_{\lambda,\nu}\bigr)$ is the quotient of the space
of $\mathfrak{pe}(2)$-invariant bilinear differential operators satisfying
conditions \eqref{rel} and \eqref{coc-even} or \eqref{coc-odd} modulo the
operators $J_{dB}$, where $B$ runs over the $\mathfrak{pe}(2)$-invariant
operators in $\mathcal{D}^{\mu,\omega}_{\lambda,\nu}$. The answer is as
follows; for the operators~$J$, see Section~\ref{S:coh}.

\sssbegin{Theorem}[Main theorem]\label{T:main}
\textup{(i)} The even part
$\mathrm{H}^1_{\bar 0}\bigl(\mathfrak{m}(1),\mathfrak{pe}(2);
\mathcal{D}^{\mu,\omega}_{\lambda,\nu}\bigr)$
is one-dimensional in the following cases:
\[
\begin{aligned}
&\mu-\lambda=-1,\ \ \omega-\nu=\tfrac12 &&\text{for all }(\lambda,\nu);\\
&\mu-\lambda=-2,\ \ \omega-\nu=1 &&\text{for all }(\lambda,\nu);\\
&\mu-\lambda=-2,\ \ \omega=\nu=\tfrac12 &&\text{for all }\lambda;\\
&(\lambda,\nu;\mu,\omega)=\bigl(1,\tfrac12;-2,2\bigr),\ \
\bigl(2,-1;-1,\tfrac12\bigr),\\
& \qquad \qquad \qquad\bigl(0,0;-3,\tfrac12\bigr),\ \
\bigl(3,\tfrac12;0,1\bigr),
\end{aligned}
\]
and is trivial otherwise.

\textup{(ii)} The odd part
$\mathrm{H}^1_{\bar 1}\bigl(\mathfrak{m}(1),\mathfrak{pe}(2);
\mathcal{D}^{\mu,\omega}_{\lambda,\nu}\bigr)$
is two-dimensional for
\[
(\lambda,\nu;\mu,\omega)=\bigl(0,0;-2,\tfrac12\bigr),\ \
\bigl(2,\tfrac12;0,1\bigr);
\]
it is one-dimensional in the following cases:
\[
\begin{aligned}
&\mu-\lambda=-1,\ \ \omega=\nu=\tfrac12 &&\text{for all }\lambda;\\
&\mu-\lambda=-2,\ \ \omega-\nu=\tfrac12,\ \ \lambda\neq 1,
&&\text{except for the two quadruples above};\\
&\mu-\lambda=-3,\ \ \omega-\nu=1,\ \ \nu=\pm\tfrac12,\ \ \lambda\neq\tfrac32,
\end{aligned}
\]
and is trivial otherwise.

The cocycles spanning these spaces are given in Table~\ref{tab:cocycles}.
\end{Theorem}

\begin{table}[ht]
\caption{Cocycles representing the nontrivial cohomology classes. The
cocycle~$C$ is recovered from the operator~$J_C$ by
$C(M_f)=(-1)^{p(f)}J_C(f,\cdot)$, see \eqref{JC}.}\label{tab:cocycles}
\renewcommand{\arraystretch}{1.3}
\[
\begin{array}{|c|c|l|l|l|}
\hline
p(C)&(\mu-\lambda,\ \omega-\nu)&(\lambda,\nu)&J_C&\text{defined in}\\
\hline
\bar 0&(-1,\frac12)&\text{any}&J_3^{A}&\text{Lemma \ref{L:relA}}\\
\bar 0&(-2,1)&\text{any}&J_4^{A}&\text{Lemma \ref{L:relA}}\\
\bar 0&(-3,\frac32)&(1,\frac12),\ (2,-1)&J_5^{A}&\text{Lemma \ref{L:relA}}\\
\bar 0&(-2,0)&\nu=\frac12&J_6^{B}&\text{Lemma \ref{L:relB}}\\
\bar 0&(-3,\frac12)&(0,0),\ (3,\frac12)&J_7^{B}&\text{Lemma \ref{L:relB}}\\
\hline
\bar 1&(-1,0)&\nu=\frac12&J_4&\text{Lemma \ref{L:relE}}\\
\bar 1&(-2,\frac12)&\lambda\neq 1;\ (\lambda,\nu)\neq(0,0),(2,\frac12)&
(\lambda-4\nu)J_5^{(1)}-\lambda(2\nu-1)J_5^{(2)}&\text{Lemma \ref{L:relE}}\\
\bar 1&(-2,\frac12)&(0,0),\ (2,\frac12)&J_5^{(1)},\ J_5^{(2)}&
\text{Lemma \ref{L:relE}}\\
\bar 1&(-3,1)&\nu=\frac12,\ \lambda\neq\frac32&J_6^{(1)}+2\lambda J_6^{(2)}&
\text{Lemma \ref{L:relE}}\\
\bar 1&(-3,1)&\nu=-\frac12,\ \lambda\neq\frac32&
J_6^{(1)}+2(\lambda-1)J_6^{(2)}&\text{Lemma \ref{L:relE}}\\
\hline
\end{array}
\]
\end{table}

\section{Differentiability of relative cocycles}\label{diff}
Here we prove Theorem~\ref{T:diff}. The Peetre-type argument of \cite{LOv}
relies on locality and does not apply to polynomial generating functions; we
use the $\mathbb{Z}$-grading and the $\mathfrak{pe}(2)$-equivariance instead.
\subsection{A difference equation}
For $j\geq 0$, the \emph{falling factorial} is the polynomial
\[
(t)_j:=t(t-1)\cdots(t-j+1),\qquad (t)_0:=1,
\]
see \cite[\S 2.6]{GKP}. Since $(t)_j$ is of degree~$j$, the polynomials
$(t)_j$, where $j\geq 0$, form a basis of $\mathbb{C}[t]$.

We say that a sequence $x=(x_n)_{n\geq 0}$ of complex numbers
is \emph{polynomial} if there exists $x(t)\in\mathbb{C}[t]$ such
that $x_n=x(n)$ for all $n\geq 0$; equivalently, if
\[
x_n=\sum_{0\leq j\leq R}c_j\,(n)_j\qquad\text{for all } n\geq 0
\]
with some $R$ and $c_j\in\mathbb{C}$. Let $\mathcal{E}$ be the vector space of
polynomial sequences, and let $e_j\in\mathcal{E}$ be the sequence
$e_j(n):=(n)_j$; the sequences $e_j$ form a basis of~$\mathcal{E}$.
For $m\in\mathbb{Z}$ and any sequence $x=(x_n)_{n\geq 0}$, set
\[
(L_mx)_n:=(n-m)x_n-nx_{n-1}\quad\text{for } n\geq 0,
\ \text{ where } x_{-1}:=0.
\]

\sssbegin{Lemma}\label{L:diffeq}
\textup{(i)} ${\mathscr L}_me_j=(j-m)e_j$.

\textup{(ii)} $\mathrm{Ker}\,{\mathscr L}_m=\mathbb{C}e_m$ if $m\geq 0$,
and $\mathrm{Ker}\,{\mathscr L}_m=0$ if $m<0$.

\textup{(iii)} If ${\mathscr L}_mx\in\mathcal{E}$, then $x\in\mathcal{E}$.
\end{Lemma}

\begin{proof}
(i) Follows from $n\,e_j(n-1)=e_{j+1}(n)=(n-j)\,e_j(n)$.

(ii) Let $(n-m)x_n=nx_{n-1}$ for all $n\geq 0$. By induction, $x_n=0$ for
all $n<m$, and for all~$n$ if $m<0$. If $m\geq 0$, then $x_m$ is arbitrary
and $x_n=\frac{n}{n-m}x_{n-1}$ for $n>m$,
so $x_n=\binom{n}{m}x_m=\frac{x_m}{m!}e_m(n)$.

(iii) Let ${\mathscr L}_mx=\sum_{0\leq j\leq R}p_je_j$. Set
\[
y:=\sum_{j\neq m}\frac{p_j}{j-m}\,e_j\in\mathcal{E}\qquad\text{and}\qquad
z:=x-y .
\]
By~(i), ${\mathscr L}_my=\sum_{j\neq m}p_je_j$, so
\begin{equation}\label{Lz}
{\mathscr L}_mz=p_me_m,
\end{equation}
where we set $p_m:=0$ if $m<0$ or $m>R$. We claim that $p_m=0$ in all cases.
Indeed, let $0\leq m\leq R$. For $n<m$, we have $e_m(n)=(n)_m=0$, so
\eqref{Lz} reads $(n-m)z_n=nz_{n-1}$, and by induction on~$n$, starting
from $z_{-1}=0$, we get $z_0=\dots=z_{m-1}=0$. For $n=m$, the left-hand side
of \eqref{Lz} is $(m-m)z_m-mz_{m-1}=0$, whereas the right-hand side
is $p_m\,(m)_m=p_m\,m!$. Hence, $p_m=0$.

Thus, ${\mathscr L}_mz=0$, i.e., $z\in\mathrm{Ker}\,{\mathscr L}_m$. By~(ii),
$\mathrm{Ker}\,{\mathscr L}_m$ is either $0$ or $\mathbb{C}e_m$, so $z\in\mathcal{E}$.
Therefore, $x=y+z\in\mathcal{E}$.
\end{proof}

\sssbegin{Lemma}\label{L:recon}
Let $h\in\mathbb{Z}$, and let $x\in\mathcal{E}$ be such that $x_n=0$
for $0\leq n<h$. Then, there exists a differential operator~$R$ in~$q$ with
polynomial coefficients such that $R(q^n)=x_nq^{n-h}$ for all $n\geq 0$.
\end{Lemma}

\begin{proof}
Set $h_+:=\max(h,0)$, and let $x(t)\in\mathbb{C}[t]$ be the polynomial such
that $x_n=x(n)$. By hypothesis, $x(t)$ vanishes at $t=0,1,\dots,h_+-1$;
hence, it is divisible by $t(t-1)\cdots(t-h_++1)=(t)_{h_+}$:
\[
x(t)=(t)_{h_+}\,y(t),\qquad y(t)\in\mathbb{C}[t].
\]
The polynomials $(t-h_+)_k=(t-h_+)(t-h_+-1)\cdots(t-h_+-k+1)$, where
$k\geq 0$, also form a basis of $\mathbb{C}[t]$, since $(t-h_+)_k$ is of
degree~$k$. So $y(t)=\sum_kc'_k\,(t-h_+)_k$. Since
\[
(t)_{h_+}\,(t-h_+)_k=t(t-1)\cdots(t-h_++1)\cdot(t-h_+)\cdots(t-h_+-k+1)
=(t)_{h_++k},
\]
we get
\[
x(t)=\sum_{k\geq 0}c'_k\,(t)_{h_++k}=\sum_{j\geq h_+}c_j\,(t)_j,\qquad
\text{where } c_j:=c'_{j-h_+}.
\]
Thus, only the $(t)_j$ with $j\geq h_+\geq h$ enter the expansion of $x(t)$.
Set
\[
R:=\sum_{j\geq h_+}c_j\,q^{j-h}\partial_q^{\,j};
\]
the exponents $j-h$ are non-negative, so $R$ is a differential operator
with polynomial coefficients. Since $\partial_q^{\,j}(q^n)=(n)_j\,q^{n-j}$,
we have
\[
R(q^n)=\sum_{j\geq h_+}c_j\,(n)_j\,q^{n-h}=x_n\,q^{n-h}.\qedhere
\]
\end{proof}
\subsection{Four sequences of operators}
Let $C\in Z^1\bigl(\mathfrak{m}(1),\mathfrak{pe}(2);
\mathcal{D}^{\mu,\omega}_{\lambda,\nu}\bigr)$ be a nonzero homogeneous
cocycle; set $\varepsilon:=(-1)^{p(C)}$. The cocycle~$C$ is determined by the
operators
\[
A_n:=C(M_{q^n}),\quad B_n:=C(M_{q^n\xi}),\quad D_n:=C(M_{q^n\tau}),\quad
F_n:=C(M_{q^n\xi\tau}),\qquad n\geq 0.
\]

\ssbegin{Lemma}\label{L:rec}
We have \textup{(}here $S_{-1}:=0$ for $S=A,B,D,F$\textup{)}
\[
\begin{array}{llll}
M_\xi\cdot A_n=nA_{n-1},& M_\xi\cdot B_n=nB_{n-1},&
M_\xi\cdot D_n=B_n+nD_{n-1},& M_\xi\cdot F_n=nF_{n-1},\\[2mm]
M_1\cdot A_n=0,& M_1\cdot B_n=0,& M_1\cdot D_n=2\varepsilon A_n,&
M_1\cdot F_n=-2\varepsilon B_n,\\[2mm]
M_{q^2}\cdot A_n=0,& M_{q^2}\cdot B_n=-2\varepsilon A_{n+1},&
M_{q^2}\cdot D_n=0,& M_{q^2}\cdot F_n=-2\varepsilon D_{n+1},\\[2mm]
\multicolumn{2}{l}{M_{\tau\xi}\cdot A_n=\varepsilon\bigl((2-n)B_n+nD_{n-1}\bigr),}&
M_{\tau\xi}\cdot D_n=\varepsilon(1-n)F_n,&
M_{\tau\xi}\cdot B_n=-\varepsilon nF_{n-1}.
\end{array}
\]
\end{Lemma}

\begin{proof}
By Lemma~\ref{L:equiv}, for every~$Y=M_y\in\mathfrak{pe}(2)$, we have~$Y\cdot C(M_g)=(-1)^{p(Y)p(C)}C(M_{\{y,g\}})$, i.e., $Y\cdot C(M_g)=C(M_{\{y,g\}})$ for the even~$Y=M_\xi$, and~$Y\cdot C(M_g)=\varepsilon_C\,C(M_{\{y,g\}})$ for the odd~$Y=M_1$, $M_{q^2}$,~$M_{\tau\xi}$. By formula~\eqref{odd-poisson}, the brackets needed are
\[
\begin{array}{ll}
\{\xi,q^n\}=nq^{n-1}, & \{\xi,q^n\xi\}=nq^{n-1}\xi,\\
\{\xi,q^n\tau\}=q^n\xi+nq^{n-1}\tau, & \{\xi,q^n\xi\tau\}=nq^{n-1}\xi\tau,\\
\{1,q^n\}=0, & \{1,q^n\xi\}=0,\\
\{1,q^n\tau\}=2q^n, & \{1,q^n\xi\tau\}=-2q^n\xi,\\
\{q^2,q^n\}=0, & \{q^2,q^n\xi\}=-2q^{n+1},\\
\{q^2,q^n\tau\}=0, & \{q^2,q^n\xi\tau\}=-2q^{n+1}\tau,\\
\{\tau\xi,q^n\}=(2-n)q^n\xi+nq^{n-1}\tau, & \{\tau\xi,q^n\xi\}=-nq^{n-1}\xi\tau,\\
\{\tau\xi,q^n\tau\}=(1-n)q^n\xi\tau, & \{\tau\xi,q^n\xi\tau\}=0.
\end{array}
\]
Applying~$C$ to them, we get the~$16$ identities; e.g., $M_\xi\cdot A_n=C(M_{\{\xi,q^n\}})=C(M_{nq^{n-1}})=nA_{n-1}$.
\end{proof}

\ssbegin{Lemma}\label{L:order}
There exists~$N$ such that $\mathrm{ord}\,S_n\leq N$ for all $n\geq 0$
and $S=A,B,D,F$.
\end{Lemma}

\begin{proof}
For any $X\in\mathfrak{m}(1)$ and $P\in\mathcal{D}^{\mu,\omega}_{\lambda,\nu}$,
we have $\mathrm{ord}(X\cdot P)\leq\mathrm{ord}\,P$, since $L_X$ is the sum of
a vector field and a function, and the supercommutator with a vector field
does not raise the order. Hence, the last two rows of Lemma~\ref{L:rec} imply
\[
\mathrm{ord}\,D_{n+1}\leq\mathrm{ord}\,F_n\leq\mathrm{ord}\,D_n
\quad\text{for } n\geq 2,
\]
and the second row implies $\mathrm{ord}\,A_n\leq\mathrm{ord}\,D_n$
and $\mathrm{ord}\,B_n\leq\mathrm{ord}\,F_n$. Thus, the orders of
all $S_n$ with $n\geq 2$ do not exceed $\mathrm{ord}\,D_2$; and there are only
eight operators $S_n$ with $n<2$.
\end{proof}

\subsection{The coefficients}
By Lemmas \ref{LemNormalForm} and \ref{L:order},
\[
S_n=\sum_{P\in\mathcal{P}_N}\psi^S_{P,n}\,P,\qquad
\psi^S_{P,n}\in\mathbb{C}[q\,|\,\xi,\tau],\qquad S=A,B,D,F.
\]
Set $\kappa:=2(\lambda+\nu-\mu-\omega)$ and
\[
r_S(P):=s_S-d(P)+\kappa,\quad\text{where }
s_A=2,\ s_B=1,\ s_D=0,\ s_F=-1.
\]

\ssbegin{Lemma}\label{L:coef}
We have $\kappa\in\mathbb{Z}$. For every $S$ and~$P$, we have
\begin{equation}\label{psi}
\psi^S_{P,n}=a_n\,q^{n-r}+b_n\,\xi q^{n-r-1}+c_n\,\tau q^{n-r-2}
+d_n\,\xi\tau q^{n-r-3},\qquad\text{where } r=r_S(P),
\end{equation}
and where $a,b,c,d\in\mathcal{E}$. \textup{(}A~coefficient is set to
be~$0$ whenever the exponent of~$q$ at it is negative.\textup{)}
\end{Lemma}

\begin{proof}
\emph{The form \eqref{psi}.} Since $C(M_\tau)=0$ and
$[M_\tau,M_f]=(\deg f-2)M_f$, Lemma~\ref{L:equiv} implies
\[
M_\tau\cdot A_n=(n-2)A_n,\quad M_\tau\cdot B_n=(n-1)B_n,\quad
M_\tau\cdot D_n=nD_n,\quad M_\tau\cdot F_n=(n+1)F_n.
\]
By Lemma~\ref{lem:pe2-density-action}, $L_{M_\tau}=2\tau\partial_\tau+q\partial_q
+\xi\partial_\xi-2(\lambda+\nu)$ on $\mathcal{F}_{\lambda,\nu}$;
besides, $[M_\tau,P]=-d(P)P$. Hence, for a polynomial~$\psi$ homogeneous of
degree~$s$, we get $M_\tau\cdot(\psi P)=(s-d(P)+\kappa)\,\psi P$. Therefore,
$\psi^S_{P,n}$ is homogeneous of degree $n-r_S(P)$, which is
formula~\eqref{psi}. Since $C\neq 0$, some of the numbers $n-r_S(P)$ is an
integer; so $\kappa\in\mathbb{Z}$.

\emph{The sequences.} The operator $L_{M_\xi}=\xi\partial_\tau+\partial_q$
does not depend on the weights and supercommutes with~$P$,
so $M_\xi\cdot(\psi P)=M_\xi(\psi)\,P$. Applying $M_\xi$ to \eqref{psi}, we
get
\[
(n-r)a_n\,q^{n-r-1}+\bigl((n-r-1)b_n+c_n\bigr)\xi q^{n-r-2}
+(n-r-2)c_n\,\tau q^{n-r-3}+(n-r-3)d_n\,\xi\tau q^{n-r-4}.
\]
For $S=A,B,F$, the first row of Lemma~\ref{L:rec} yields $M_\xi(\psi^S_{P,n})
=n\,\psi^S_{P,n-1}$, i.e.,
\[
{\mathscr L}_ra=0,\qquad {\mathscr L}_{r+2}c=0,\qquad {\mathscr L}_{r+3}d=0,\qquad {\mathscr L}_{r+1}b=-c.
\]
By Lemma~\ref{L:diffeq}, we have $a,c,d\in\mathcal{E}$, and then
$b\in\mathcal{E}$. For $S=D$, let $\alpha,\beta,\gamma,\delta\in\mathcal{E}$
be the sequences corresponding to $\psi^B_{P,n}$;
since $r_B(P)=r_D(P)+1$, the
relation $M_\xi\cdot D_n=B_n+nD_{n-1}$ yields, for $r=r_D(P)$,
\[
{\mathscr L}_ra=\alpha,\qquad {\mathscr L}_{r+2}c=\gamma,\qquad {\mathscr L}_{r+3}d=\delta,\qquad
{\mathscr L}_{r+1}b=\beta-c,
\]
and Lemma~\ref{L:diffeq}(iii) again gives $a,c,d\in\mathcal{E}$, and
then $b\in\mathcal{E}$.
\end{proof}

\subsection{Proof of Theorem~\ref{T:diff}}
Fix $S$ and~$P$. In formula \eqref{psi}, the sequences $a$, $b$, $c$, $d$
vanish for $n$ smaller than $r$, $r+1$, $r+2$, $r+3$, respectively. By
Lemma~\ref{L:recon}, there exist differential operators $R_0,\dots,R_3$
in~$q$ such that
\[
R^S_P:=R_0+\xi R_1+\tau R_2+\xi\tau R_3\quad\text{satisfies}\quad
R^S_P(q^n)=\psi^S_{P,n}\ \text{ for all } n\geq 0.
\]
The operators
\[
\pi_0:=(1-\xi\partial_\xi)(1-\tau\partial_\tau),\quad
\pi_\xi:=\partial_\xi(1-\tau\partial_\tau),\quad
\pi_\tau:=\partial_\tau(1-\xi\partial_\xi),\quad
\pi_{\xi\tau}:=\partial_\tau\partial_\xi
\]
send $f=f_0(q)+\xi f_1(q)+\tau f_2(q)+\xi\tau f_3(q)$ to $f_0$, $f_1$, $f_2$,
$f_3$, respectively. Set
\[
R_P:=R^A_P\,\pi_0+R^B_P\,\pi_\xi+R^D_P\,\pi_\tau+R^F_P\,\pi_{\xi\tau}.
\]
Then, $C(M_f)=\sum_{P\in\mathcal{P}_N}R_P(f)\,P$ for $f=q^n$, $q^n\xi$,
$q^n\tau$, $q^n\xi\tau$, and hence for all~$f$. Finally,
$(-1)^{p(f)}f=\Theta(f)$, where
$\Theta:=(1-2\xi\partial_\xi)(1-2\tau\partial_\tau)$, so
\[
J_C(f,\varphi)=\sum_{P\in\mathcal{P}_N}R_P\bigl(\Theta(f)\bigr)\,P(\varphi)
\]
is a bilinear differential operator. \qed

\ssbegin{Remark}
The relative coboundaries $dB$ are differentiable, since $L_{M_f}$ is a
differential operator in~$f$. Therefore, the relative cohomology and the
differentiable relative cohomology coincide.
\end{Remark}

\section{Invariant differential operators}\label{S:inv}

By Corollary~\ref{C:inv}, we need the $\mathfrak{pe}(2)$-invariant unary
and binary differential operators. Since ${\cal D}_\xi$, ${\cal D}_q$, $\partial_\tau$
supercommute with $M_1$, $M_q$, $M_\xi$, an operator is invariant under
these three elements if and only if its coefficients in the normal form of
Lemma~\ref{LemNormalForm} are constants. For binary operators, we write
\[
(P_1\otimes P_2)(\varphi,\psi):=(-1)^{p(P_2)p(\varphi)}P_1(\varphi)\,P_2(\psi).
\]
For a monomial ${\cal D}_\xi^{a}{\cal D}_q^{\varepsilon}\partial_\tau^{\delta}$,
set $w_1:=a+\delta$ and $w_2:=\varepsilon+\delta$; for $P_1\otimes P_2$, add
these numbers over the two factors. The \emph{degree} is $k:=w_1+w_2$. The
torus acts on a monomial by a scalar, and it follows from
Lemma~\ref{lem:pe2-density-action} that an invariant operator is a linear combination of
monomials with the same $(w_1,w_2)$, and
\begin{equation}\label{target}
\text{its target is }\ \mathcal{F}_{\lambda-w_1,\ \nu+\frac{w_1-w_2}{2}}
\ \text{ (unary)},\qquad
\mathcal{F}_{\lambda_1+\lambda_2-w_1,\ \nu_1+\nu_2+\frac{w_1-w_2}{2}}
\ \text{ (binary)}.
\end{equation}
Thus, only the invariance under $M_{q^2}$ and $M_{\tau\xi}$ has to be
verified. The parity of the operator is that of~$w_2$.

\subsection{Unary operators} Bol \cite{Bol} observed that, for every $k\geq 1$, the
operator $\frac{d^k}{dx^k}$ is invariant under the projective action
of $\mathfrak{sl}(2)$ when it is considered as an operator from the tensor
densities of weight $\frac{1-k}{2}$ to those of
weight $\frac{1+k}{2}$ on the line; together with the scalar operators,
these exhaust the $\mathfrak{sl}(2)$-invariant differential operators
between spaces of tensor densities. The analogs of these \emph{Bol
operators} invariant under the maximal subalgebra of the Lie superalgebra of
contact vector fields on the $1|n$-dimensional superstring were classified
in \cite{BLS}; in particular, for $\mathfrak{pe}(2)\subset\mathfrak{m}(1)$,
the operators $B_k$ below were found there. The family $\widetilde B_2$,
missing in \cite[Theorem~5.1]{BLS}, was found in \cite{BLLS}. 

\sssbegin{Proposition}\label{P:unary}
The $\mathfrak{pe}(2)$-invariant differential
operators $\mathcal{F}_{\lambda,\nu}\to\mathcal{F}_{\mu,\omega}$ are
spanned by the following ones:

\textup{1)} the identity, for $(\mu,\omega)=(\lambda,\nu)$;

\textup{2)} $\widetilde B_2:={\cal D}_q{\cal D}_\xi+2(\lambda-1)\partial_\tau
={\cal D}_\xi {\cal D}_q+2\lambda\,\partial_\tau\colon
\mathcal{F}_{\lambda,\nu}\to\mathcal{F}_{\lambda-1,\nu}$, for every~$\lambda$;

\textup{3)} the Bol operators, for $k\geq 1$,
\[
B_k:={\cal D}_q(-{\cal D}_\xi)^{k-1}+(k-1)(-{\cal D}_\xi)^{k-2}\partial_\tau
=(-1)^{k-1}\bigl({\cal D}_\xi^{k-1}{\cal D}_q+(k-1){\cal D}_\xi^{k-2}\partial_\tau\bigr)\colon
\mathcal{F}_{\frac{k-1}{2},\nu}\to\mathcal{F}_{\frac{1-k}{2},\,\nu-1+\frac{k}{2}}.
\]
In particular, $B_2=-\widetilde B_2$ at $\lambda=\frac12$, and every
non-scalar invariant operator is odd.
\end{Proposition}

\subsection{Binary operators} The $\mathfrak{sl}(2)$-invariant bilinear differential operators on tensor
densities on the line are known as Gordan's \emph{transvectants} in
invariant theory and as the \emph{Rankin--Cohen brackets} in the theory of
modular forms; for their analogs on superstrings with a contact structure,
see \cite{BLLS} and references therein. The $\mathfrak{pe}(2)$-invariant
operators needed here were classified in \cite{BLLS}; we recall the answer.

Let $J\colon\mathcal{F}_{\lambda_1,\nu_1}\otimes\mathcal{F}_{\lambda_2,\nu_2}
\to\mathcal{F}_{\mu,\omega}$ be an invariant operator of degree~$k$; its
target is given by \eqref{target}. Set $a:=2\lambda_1$, $b:=2\lambda_2$.
We have $0\leq w_2\leq 4$. For $w_2=0$, the only invariant operator is the
product $1\otimes 1$ (for $k=0$); for $w_2=4$, there are none. 

Following
\cite{BLLS}, we say that $J$ is of \emph{odd Type~A} if $w_2=1$,
of \emph{odd Type~B} if $w_2=3$, and of \emph{even Type~B} if $w_2=2$. The
following classification is obtained in \cite{BLLS}.
\subsubsection{Odd Type A: $w_2=1$, the target is
$\mathcal{F}_{\lambda_1+\lambda_2-k+1,\ \nu_1+\nu_2+\frac{k-2}{2}}$}\label{Odd-type-A-op}
For $k=1$, the invariant operators
are $A_0\,1\otimes D_q+E_1\,D_q\otimes 1$,
where $\lambda_2A_0+\lambda_1E_1=0$. For $k=2$, the space of invariant
operators is three-dimensional for all weights:
\[
A_0\,1\otimes D_\xi D_q+A_1\bigl(D_\xi\otimes D_q+D_q\otimes D_\xi\bigr)
+E_2\,D_\xi D_q\otimes 1+(bA_0+aA_1)\,1\otimes\partial_\tau
+(bA_1+aE_2)\,\partial_\tau\otimes 1.
\]
For $k\geq 3$, the invariant operators are of the form
\begin{equation}\label{oddA}
\begin{aligned}
J={}&\sum_{0\leq i\leq k-1}A_i\,D_\xi^{i}\otimes D_\xi^{k-i-1}D_q
+\sum_{0\leq i\leq k-2}B_i\,D_\xi^{i}\otimes D_\xi^{k-i-2}\partial_\tau\\
&+\sum_{1\leq i\leq k}E_i\,D_\xi^{i-1}D_q\otimes D_\xi^{k-i}
+\sum_{2\leq i\leq k}F_i\,D_\xi^{i-2}\partial_\tau\otimes D_\xi^{k-i},
\end{aligned}
\end{equation}
where
\begin{equation}\label{oddA-rel}
\begin{gathered}
B_i=(k-i-1)A_i,\qquad E_i=\tfrac{i}{k-i}A_i\ \ (1\leq i\leq k-1),\qquad
F_i=(i-1)E_i,\\
(i+1)(a-i)A_{i+1}+(k-i-1)(b-k+i+1)A_i=0\ \ (0\leq i\leq k-2),\qquad
(k-1-a)E_k=b\,A_{k-1}.
\end{gathered}
\end{equation}
The space of solutions is two-dimensional if $a,b\in\{0,1,\dots,k-1\}$
and $a+b\geq k-1$; otherwise, it is one-dimensional.
\subsubsection{Odd Type B: $w_2=3$, the target is
$\mathcal{F}_{\lambda_1+\lambda_2-k+3,\ \nu_1+\nu_2+\frac{k-6}{2}}$}\label{Nofor4}
There are no invariant operators for $k\leq 4$. For $k\geq 5$, they are of
the form
\begin{equation}\label{oddB}
\begin{aligned}
J=\sum_{3\leq i\leq k-2}C_i\Bigl(&D_\xi^{i-3}D_q\partial_\tau\otimes
D_\xi^{k-i-2}\bigl(D_\xi D_q+b\,\partial_\tau\bigr)\\
&+\bigl(D_\xi^{i-2}D_q+a\,D_\xi^{i-3}\partial_\tau\bigr)\otimes
D_\xi^{k-i-2}D_q\partial_\tau\Bigr),
\end{aligned}
\end{equation}
where
\begin{equation}\label{oddB-rel}
(i-2)(a-i+1)\,C_{i+1}+(k-i-2)(b-k+i+1)\,C_i=0\quad
\text{for } 3\leq i\leq k-3.
\end{equation}
The space of solutions is two-dimensional if $a,b\in\{2,\dots,k-4\}$
and $a+b\geq k-2$; otherwise, it is one-dimensional.

\subsubsection{Even Type B: $w_2=2$, the target is
$\mathcal{F}_{\lambda_1+\lambda_2-k+2,\ \nu_1+\nu_2+\frac{k-4}{2}}$}
The invariant operators are of the form
\begin{equation}\label{evB}
\begin{aligned}
J={}&\sum_{0\leq i\leq k-2}A_i\,D_\xi^{i}D_q\otimes D_\xi^{k-i-2}D_q
+\sum_{0\leq i\leq k-3}\Bigl(B_i\,D_\xi^{i}D_q\otimes D_\xi^{k-i-3}\partial_\tau
+C_i\,D_\xi^{i}\partial_\tau\otimes D_\xi^{k-i-3}D_q\\
&+D_i\,D_\xi^{i}D_q\partial_\tau\otimes D_\xi^{k-i-3}
+E_i\,D_\xi^{i}\otimes D_\xi^{k-i-3}D_q\partial_\tau\Bigr)
+\sum_{0\leq i\leq k-4}F_i\,D_\xi^{i}\partial_\tau\otimes
D_\xi^{k-i-4}\partial_\tau.
\end{aligned}
\end{equation}
The invariance under $M_{\tau\xi}$ is equivalent to the relations
\begin{equation}\label{evB-tx}
\begin{gathered}
B_i=bA_i-D_{i-1},\qquad E_i=C_{i-1}-aA_i\qquad(0\leq i\leq k-3;\
C_{-1}=D_{-1}:=0),\\
C_{k-3}=aA_{k-2},\qquad D_{k-3}=bA_{k-2},\qquad
F_i=bC_i-aD_i\quad(0\leq i\leq k-4),
\end{gathered}
\end{equation}
and the invariance under $M_{q^2}$ is equivalent to the relations
\begin{equation}\label{evB-q2}
\begin{aligned}
(i+2)(i+1)A_{i+2}&=(i+1)C_{i+1}+(k-i-3)D_i,\\
(k-i-2)(k-i-3)A_i&=(k-i-3)B_i-(i+1)E_{i+1}
&&(0\leq i\leq k-4),\\
(i+2)(i+1)B_{i+2}&=(k-i-3)(k-i-4)D_i+(i+1)F_{i+1},\\
(k-i-3)(k-i-4)C_i&=(k-i-4)F_i-(i+2)(i+1)E_{i+2}
&&(0\leq i\leq k-5).
\end{aligned}
\end{equation}
The dimension of the space of invariant operators is as follows:
\[
\begin{array}{c|c|c|c|c}
k&2&3&4&\geq 5\\
\hline
\dim&1 \text{ if } a=b=0;\ 0 \text{ otherwise}&2&3&
4 \text{ on } R^{(2)}_k;\ \ 3 \text{ on } R_k\setminus R^{(2)}_k;\ \
2 \text{ otherwise}
\end{array}
\]
where
\[
\begin{aligned}
R_k&:=\{(a,b)\in\mathbb{Z}^2\mid 1\leq a,b\leq k-2,\ \
k-2\leq a+b\leq 2k-5\},\\
R^{(2)}_k&:=\{(a,b)\in\mathbb{Z}^2\mid 2\leq a,b\leq k-3,\ \
k-1\leq a+b\leq 2k-6\}.
\end{aligned}
\]
For example, $\widetilde B_2\otimes\widetilde B_2$ is an invariant operator
of degree~$4$ for all weights.
In Lemma~\ref{L:equiv}, we proved that every
relative~\(1\)-cocycle, when viewed as a binary operator, is~%
\(\mathfrak{pe}(2)\)-invariant.  We can therefore reduce the
cohomological problem to the classification of~%
\(\mathfrak{pe}(2)\)-invariant bilinear differential operators.
We shall use the classification obtained in~\cite{BLLS}, organized
according to the parity and the Cartan weights of the operators.
\section{Computation of the cohomology}\label{S:coh}

By Corollary~\ref{C:inv} and Lemma~\ref{L:cocycle}, we have to find, for
each type and each degree~$k$, the invariant operators
$J\colon\mathcal{F}_{1,0}\otimes\mathcal{F}_{\lambda,\nu}\to
\mathcal{F}_{\mu,\omega}$ of Section~\ref{S:inv}
\textup{(}with $(\lambda_1,\nu_1)=(1,0)$
and $(\lambda_2,\nu_2)=(\lambda,\nu)$, i.e., $a=2$ and $b=2\lambda$\textup{)}
that satisfy the relative condition~\eqref{rel} and the cocycle condition,
and then to single out the coboundaries.

We denote the odd operators of
Type~A and Type~B of degree~$k$ by $J_k^A$ and $J_k^B$, respectively, and
the even ones by~$J_k$.

\subsection{Three general facts}
\sssbegin{Lemma}\label{L:rel}
Let $J=\sum_QP_Q\otimes Q$, where $Q$ runs over the
monomials ${\cal D}_\xi^{a}{\cal D}_q^{\varepsilon}\partial_\tau^{\delta}$ and the $P_Q$
are differential operators with constant coefficients. Then, $J$ satisfies
condition \eqref{rel} if and only if every $P_Q$ belongs to the space
\[
\mathcal{N}:=\mathrm{Span}\bigl({\cal D}_\xi^{2}{\cal D}_q+2{\cal D}_\xi\partial_\tau;\ \
{\cal D}_\xi^{s},\ {\cal D}_\xi^{s}{\cal D}_q\ (s\geq 3);\ \ {\cal D}_\xi^{s}\partial_\tau\ (s\geq 2);\ \
{\cal D}_\xi^{s}{\cal D}_q\partial_\tau\ (s\geq 1)\bigr).
\]
\end{Lemma}

\begin{proof}
For a given~$f$, we have
$J(f,\cdot)=\sum_Q(-1)^{p(Q)p(f)}P_Q(f)\,Q$. By Lemma~\ref{LemNormalForm}, the
monomials~$Q$ are linearly independent over $\mathbb{C}[q\,|\,\xi,\tau]$;
hence, $J(f,\cdot)=0$ if and only if $P_Q(f)=0$ for all~$Q$.
Since $\mathfrak{pe}(2)$ is spanned by the fields $M_f$ with
\[
f\in\{1,\ q,\ q^2,\ \xi,\ \tau,\ q\xi,\ q\tau,\ \tau\xi\},
\]
condition \eqref{rel} means that every $P_Q$ annihilates these eight functions.
Let us describe the operators with constant coefficients that do so.
The nonzero values of the monomials different from~$1$ on these functions
are as follows:
\[
\renewcommand{\arraystretch}{1.2}
\begin{array}{l|l}
q & {\cal D}_\xi\mapsto -1\\
q^2 & {\cal D}_\xi\mapsto -2q,\ \ {\cal D}_\xi^2\mapsto 2\\
\xi & {\cal D}_q\mapsto 1\\
\tau & \partial_\tau\mapsto 1,\ \ {\cal D}_q\mapsto q,\ \ {\cal D}_\xi\mapsto\xi,\ \
{\cal D}_\xi {\cal D}_q\mapsto -1\\
q\xi & {\cal D}_q\mapsto q,\ \ {\cal D}_\xi\mapsto-\xi,\ \ {\cal D}_\xi {\cal D}_q\mapsto -1\\
q\tau & \partial_\tau\mapsto q,\ \ {\cal D}_q\mapsto q^2,\ \ {\cal D}_\xi\mapsto q\xi-\tau,\ \
{\cal D}_\xi\partial_\tau\mapsto -1,\ \ {\cal D}_\xi {\cal D}_q\mapsto -2q,\ \
{\cal D}_\xi^2\mapsto -2\xi,\ \ {\cal D}_\xi^2{\cal D}_q\mapsto 2\\
\tau\xi & \partial_\tau\mapsto\xi,\ \ {\cal D}_q\mapsto q\xi-\tau,\ \
{\cal D}_q\partial_\tau\mapsto 1,\ \ {\cal D}_\xi {\cal D}_q\mapsto -2\xi
\end{array}
\]
Thus, the monomials ${\cal D}_\xi^{s}$ and ${\cal D}_\xi^{s}{\cal D}_q$ with $s\geq 3$,
${\cal D}_\xi^{s}\partial_\tau$ with $s\geq 2$, and ${\cal D}_\xi^{s}{\cal D}_q\partial_\tau$
with $s\geq 1$ annihilate all eight functions. Let
\[
P=c_0+c_1{\cal D}_\xi+c_2{\cal D}_\xi^2+c_3{\cal D}_q+c_4{\cal D}_\xi {\cal D}_q+c_5{\cal D}_\xi^2{\cal D}_q
+c_6\partial_\tau+c_7{\cal D}_\xi\partial_\tau+c_8{\cal D}_q\partial_\tau
\]
be a linear combination of the remaining monomials. By the table,
\[
\begin{array}{ll}
P(1)=c_0, & P(q)=c_0q-c_1,\\
P(q^2)=c_0q^2-2c_1q+2c_2, & P(\xi)=c_0\xi+c_3,
\end{array}
\]
so $c_0=c_1=c_2=c_3=0$. Then,
\[
P(q\xi)=-c_4,\qquad P(\tau)=c_6-c_4,\qquad
P(\tau\xi)=(c_6-2c_4)\,\xi+c_8,\qquad P(q\tau)=c_6q-2c_4q+2c_5-c_7,
\]
so $c_4=c_6=c_8=0$ and $c_7=2c_5$,
i.e., $P=c_5\bigl({\cal D}_\xi^2{\cal D}_q+2{\cal D}_\xi\partial_\tau\bigr)$.
\end{proof}

\sssbegin{Lemma}\label{L:cob}
\textup{(i)} There are no nonzero relative coboundaries among the even
cochains. Hence, every nonzero cocycle of odd Type~A or~B represents a nonzero
cohomology class.

\textup{(ii)} The odd relative coboundaries are the cochains $dB$ with
\begin{equation}\label{JdB}
J_{dB}(f,\varphi)=-(M_f\cdot B)(\varphi)
=-L_{M_f}\bigl(B\varphi\bigr)-(-1)^{p(f)}B\bigl(L_{M_f}\varphi\bigr),
\end{equation}
where either $B=\widetilde B_2$, and then $J_{dB}$ is an even operator of
degree~$4$, for every~$\lambda$; or $B=B_{k-2}$, and then $J_{dB}$ is an
even operator of degree $k\geq 3$, for $\lambda=\frac{k-3}{2}$.
\end{Lemma}
\begin{proof}
(i) Since $d$ is even, $p(dB)=p(B)$. By Proposition~\ref{P:unary}, the even invariant
operators are the scalar ones, and $d(\mathrm{id})=0$, since
$X\cdot\mathrm{id}=L_X-L_X=0$. Recall that $p(J_C)=p(C)+\bar 1$, so the even
cochains are those with $J_C$ of odd Type~A or~B.

(ii) By Proposition~\ref{P:unary}, the odd invariant operators are the multiples
of $\widetilde B_2$ and of $B_r$, where $r\geq 1$. Let $B$ be odd.
Since $p(M_f)=p(f)+\bar 1$, formula \eqref{dC} gives
$(dB)(M_f)=(-1)^{p(f)+1}M_f\cdot B$, and then \eqref{JC} gives
$J_{dB}(f,\cdot)=-M_f\cdot B$. By \eqref{Mf-action},
$M_f\cdot B=L_{M_f}\circ B+(-1)^{p(f)}B\circ L_{M_f}$, which
proves \eqref{JdB}. The target of an even operator of degree~$k$ is
$\mathcal{F}_{\lambda-k+3,\,\nu+\frac{k-4}{2}}$. The operator
$\widetilde B_2$ shifts the weights by $(-1,0)$, so $k=4$; the operator
$B_r$ acts from $\mathcal{F}_{\frac{r-1}{2},\nu}$ and shifts the weights
by $(1-r,\frac r2-1)$, so $k=r+2$ and $\lambda=\frac{k-3}{2}$.
\end{proof}

\sssbegin{Remark}
The coboundary $dB$ may vanish, i.e., $B$ may be invariant under the
whole $\mathfrak{m}(1)$: this is the case for $B_1=D_q\colon
\mathcal{F}_{0,\nu}\to\mathcal{F}_{0,\nu-\frac12}$ for every~$\nu$, and
for $\widetilde B_2$ if $\nu=\frac12$, see Proposition~\ref{P:evB}.
\end{Remark}
\sssbegin{Lemma}\label{L:finite}
Let $J$ be an operator of the form \eqref{oddA}, \eqref{oddB}
or \eqref{evB}, of degree~$k$. If the cocycle condition holds for
all $f,g,\varphi\in\{q^n,\ q^n\xi,\ q^n\tau,\ q^n\xi\tau\mid 0\leq n\leq k\}$,
then it holds for all $f,g,\varphi$.
\end{Lemma}

\begin{proof}
Let $T(f,g,\varphi)$ be the right-hand side of the cocycle condition. It is
a trilinear differential operator with polynomial coefficients. The order
of~$J$ in~$\partial_q$ in each argument is at most $k-1$, whereas
$L_{M_f}$ and $\{f,g\}$ contain at most one derivative in~$q$ of each
argument; so the order of~$T$ in~$\partial_q$ in each argument is at
most~$k$. It remains to observe that a differential
operator $\sum c_{i\alpha\beta}\,\partial_q^{i}\partial_\xi^{\alpha}
\partial_\tau^{\beta}$ with $i\leq k$ that vanishes on all
$q^n\xi^{a}\tau^{b}$ with $n\leq k$ is zero: by induction
on $n+a+b$, its value on $q^n\xi^{a}\tau^{b}$ is $\pm n!\,c_{nab}$. The same
argument applies to each of the three arguments of~$T$.
\end{proof}

In what follows, ``direct computation'' means the verification of the cocycle
condition on the monomials of Lemma~\ref{L:finite}, where $\lambda$
and~$\nu$ are indeterminates.

\subsection{Odd Type A: even cohomology}\label{SS:oddA}
Recall that the target of an operator of degree~$k$
is $\mathcal{F}_{\lambda-k+2,\ \nu+\frac{k-2}{2}}$.

\sssbegin{Lemma}\label{L:relA}
For $k\leq 2$, there are no nonzero relative operators of odd Type~A.
For every $k\geq 3$ and every~$\lambda$, they form a one-dimensional space
spanned by the operator $J_k^A$ of the form \eqref{oddA} with
\begin{equation}\label{JkA}
\begin{gathered}
A_0=A_1=A_2=0,\qquad A_3=1,\qquad
A_{i+1}=\frac{(k-i-1)(2\lambda-k+i+1)}{(i+1)(i-2)}\,A_i\ \ (3\leq i\leq k-2),\\
E_k=\frac{2\lambda}{k-3}\,A_{k-1}\ \ (k\geq 4),
\end{gathered}
\end{equation}
the other coefficients being given by \eqref{oddA-rel}; for $k=3$, we
set $E_3=1$ instead of $A_3=1$. Explicitly,
\[
\begin{aligned}
J_3^A={}&\bigl({\cal D}_\xi^2{\cal D}_q+2{\cal D}_\xi\partial_\tau\bigr)\otimes 1,\\
J_4^A={}&{\cal D}_\xi^3\otimes {\cal D}_q+3\bigl({\cal D}_\xi^2{\cal D}_q+2 {\cal D}_\xi\partial_\tau\bigr)\otimes {\cal D}_\xi
+2\lambda\bigl({\cal D}_\xi^3{\cal D}_q+3{\cal D}_\xi^2\partial_\tau\bigr)\otimes 1,\\
J_5^A={}&{\cal D}_\xi^3\otimes\bigl({\cal D}_\xi {\cal D}_q+\partial_\tau\bigr)
+\tfrac{2\lambda-1}{4}\,{\cal D}_\xi^4\otimes {\cal D}_q
+\tfrac32\bigl({\cal D}_\xi^2{\cal D}_q+2{\cal D}_\xi\partial_\tau\bigr)\otimes {\cal D}_\xi^2\\
&+(2\lambda-1)\bigl({\cal D}_\xi^3{\cal D}_q+3{\cal D}_\xi^2\partial_\tau\bigr)\otimes {\cal D}_\xi
+\tfrac{\lambda(2\lambda-1)}{4}\bigl({\cal D}_\xi^4{\cal D}_q+4{\cal D}_\xi^3\partial_\tau\bigr)
\otimes 1.
\end{aligned}
\]
\end{Lemma}
\begin{proof}
For $k=1$ and $k=2$, the first factors of the operators listed in
Subsection~\ref{Odd-type-A-op} are $1$, ${\cal D}_\xi$, ${\cal D}_q$, ${\cal D}_\xi {\cal D}_q$ and $\partial_\tau$.
By Lemma~\ref{L:rel}, no nonzero combination of them with the same second factor
belongs to~$\mathcal{N}$; so there are no nonzero relative operators.

Let $k\geq 3$. In formula \eqref{oddA}, the first factors corresponding to
the second factors ${\cal D}_\xi^{k-i-1}{\cal D}_q$, ${\cal D}_\xi^{k-i-2}\partial_\tau$
and ${\cal D}_\xi^{k-i}$ are
\[
A_i{\cal D}_\xi^{i},\qquad B_i{\cal D}_\xi^{i},\qquad
E_i{\cal D}_\xi^{i-1}{\cal D}_q+F_i{\cal D}_\xi^{i-2}\partial_\tau ,
\]
respectively. By Lemma~\ref{L:rel}, the operator is relative if and only if
\[
A_i=B_i=0\ \ (i\leq 2),\qquad E_1=E_2=F_2=0,\qquad F_3=2E_3 .
\]
By \eqref{oddA-rel}, all these conditions follow from $A_0=A_1=A_2=0$.

It remains to solve the recurrence \eqref{oddA-rel} with $a=2$
and $A_0=A_1=A_2=0$. For $i=0$ and $i=1$, it holds trivially. For $i=2$,
the coefficient of $A_3$ is $(i+1)(a-i)=0$, so the equation holds as well,
and $A_3$ is arbitrary. For $i\geq 3$, it expresses $A_{i+1}$
through~$A_i$ as in \eqref{JkA}, the denominator $(i+1)(i-2)$ being nonzero.
For $k\geq 4$, the endpoint equation reads $(k-3)E_k=2\lambda A_{k-1}$. Thus,
for every~$\lambda$, all coefficients are proportional to~$A_3$, and the
space of relative operators is one-dimensional.

For $k=3$, the coefficient $A_3$ is absent, and the endpoint equation reads
$0\cdot E_3=2\lambda A_2=0$; so $E_3$ is arbitrary, $F_3=2E_3$, and all the
other coefficients vanish.
\end{proof}

\sssbegin{Proposition}\label{P:oddA}
The operator $J_k^A$ satisfies the cocycle condition \eqref{coc-odd}

\textup{1)} for all $(\lambda,\nu)$ if $k=3$ or $k=4$;

\textup{2)} only for $(\lambda,\nu)=(1,\frac12)$ and $(2,-1)$ if $k=5$;

\textup{3)} for no $(\lambda,\nu)$ if $k\geq 6$.

\noindent By Lemma~\ref{L:cob}, each of these cocycles represents a nonzero
cohomology class.
\end{Proposition}

\begin{proof}
1) Direct computation, see Lemma~\ref{L:finite}.

2), 3) Let $k\geq 5$, and let $f=q^3$, $g=\xi q^2$;
then $\{f,g\}=-3q^4$. Set $c:=(-1)^k(k-4)!$
and $\omega:=\nu+\frac{k-2}{2}$. The operator $J:=J_k^A$ enters the
computation only through
\[
A_3=1,\qquad B_3=k-4,\qquad E_3=\tfrac{3}{k-3},\qquad
A_4=\tfrac{(k-4)(2\lambda-k+4)}{4},\qquad B_4=(k-5)A_4 .
\]
For $\varphi=\xi q^{k-4}$, we have $L_{M_f}\varphi=-3q^{k-2}$
and $L_{M_g}\varphi=(k-6+4\nu)\,\xi q^{k-3}$, and
\[
\begin{gathered}
J(g,\varphi)=0,\qquad J(f,\varphi)=-6c,\qquad
J(g,q^{k-2})=-6(k-2)\,cq,\\
J(f,\xi q^{k-3})=-6(k-3)\,cq,\qquad J(q^4,\varphi)=-24(1+A_4)\,cq;
\end{gathered}
\]
besides, $L_{M_g}(1)=4\omega q$ on the target module. The right-hand side
of \eqref{coc-odd} is equal to
\[
cq\bigl(-18(k-2)-24\omega+6(k-3)(k-6+4\nu)+72(1+A_4)\bigr)
=12(k-4)\,cq\,\bigl(3\lambda+2\nu-k+1\bigr).
\]
For $\varphi=\tau q^{k-5}$, we have $L_{M_f}\varphi=-q^{k-2}$
and $L_{M_g}\varphi=-\xi q^{k-3}+(k-5+4\nu)\,\tau q^{k-4}$, and
\[
J(g,\varphi)=J(f,\varphi)=0,\qquad J(f,\tau q^{k-4})=-6\,cq,\qquad
J(q^4,\varphi)=-\tfrac{24}{k-4}A_4\,cq .
\]
The right-hand side of \eqref{coc-odd} is equal to
\[
cq\bigl(-6(k-2)-6(k-3)+6(k-5+4\nu)+18(2\lambda-k+4)\bigr)
=12\,cq\,\bigl(3\lambda+2\nu-2k+6\bigr).
\]
Thus, a cocycle must satisfy
\begin{equation}\label{two-cond}
3\lambda+2\nu=k-1\qquad\text{and}\qquad 3\lambda+2\nu=2k-6.
\end{equation}
For $k\geq 6$, these two conditions are incompatible, which proves~3).

For $k=5$, conditions \eqref{two-cond} coincide: $3\lambda+2\nu=4$. For the
triple $f=q^3$, $g=\xi\tau q$, $\varphi=1$, we have
$J(f,1)=J(g,1)=0$, $L_{M_f}(1)=0$
and $L_{M_g}(1)=-2(\lambda-\nu)\,\xi q-2\nu\tau$, and the right-hand side
of \eqref{coc-odd} is equal to $6(2\lambda^2-3\lambda+2\nu)$. Together
with $2\nu=4-3\lambda$, this gives $(\lambda-1)(\lambda-2)=0$,
i.e., $(\lambda,\nu)=(1,\frac12)$ or $(2,-1)$. For these two pairs, the
cocycle condition is verified by direct computation.
\end{proof}

\sssbegin{Remark}
Since $J_3^A(f,\varphi)=B_3(f)\,\varphi$, item~1) for $k=3$ means that
$M_f\mapsto(-1)^{p(f)}B_3(f)$ is a $1$-cocycle of $\mathfrak{m}(1)$ with
values in $\mathcal{F}_{-1,\frac12}$ that vanishes on $\mathfrak{pe}(2)$.
This is an analog of the cocycle $f\frac{d}{dx}\mapsto f'''\,dx^2$
on $\mathfrak{vect}(1)$, the infinitesimal version of the Schwarzian
derivative, see \cite{BouarroudjOvsienko1998}.
\end{Remark}
\subsection{Odd Type B: even cohomology}\label{SS:oddB}
Recall that the target of an operator of degree~$k$
is $\mathcal{F}_{\lambda-k+4,\ \nu+\frac{k-6}{2}}$.

\sssbegin{Lemma}\label{L:relB}
For $k\leq 5$, there are no nonzero relative operators of odd Type~B.
For every $k\geq 6$ and every~$\lambda$, they form a one-dimensional space
spanned by the operator $J_k^B$ of the form \eqref{oddB} with
\begin{equation}\label{JkB}
C_3=0,\qquad C_4=1,\qquad
C_{i+1}=\frac{(k-i-2)(2\lambda-k+i+1)}{(i-2)(i-3)}\,C_i\quad
(4\leq i\leq k-3).
\end{equation}
In particular, in terms of $\widetilde B_2={\cal D}_\xi {\cal D}_q+2\lambda\partial_\tau$
and $B_3={\cal D}_\xi^2{\cal D}_q+2{\cal D}_\xi\partial_\tau$, we have
\[
\begin{aligned}
J_6^B={}&{\cal D}_\xi {\cal D}_q\partial_\tau\otimes\widetilde B_2
+B_3\otimes {\cal D}_q\partial_\tau,\\
J_7^B={}&{\cal D}_\xi {\cal D}_q\partial_\tau\otimes {\cal D}_\xi\widetilde B_2
+B_3\otimes {\cal D}_\xi {\cal D}_q\partial_\tau
+(\lambda-1)\bigl({\cal D}_\xi^2{\cal D}_q\partial_\tau\otimes\widetilde B_2
+({\cal D}_\xi^3{\cal D}_q+2{\cal D}_\xi^2\partial_\tau)\otimes {\cal D}_q\partial_\tau\bigr).
\end{aligned}
\]
\end{Lemma}
\begin{proof}
For $k\leq 4$, there are no invariant operators of odd Type~B, see
Subsection~\ref{Nofor4}. Let $k\geq 5$. In formula \eqref{oddB} with $a=2$
and $b=2\lambda$, the summand with index~$i$ consists of three terms, whose
second factors are ${\cal D}_\xi^{k-i-1}{\cal D}_q$, ${\cal D}_\xi^{k-i-2}\partial_\tau$
and ${\cal D}_\xi^{k-i-2}{\cal D}_q\partial_\tau$; these second factors are different for
different~$i$. The corresponding first factors are
\[
C_i\,{\cal D}_\xi^{i-3}{\cal D}_q\partial_\tau,\qquad
2\lambda\,C_i\,{\cal D}_\xi^{i-3}{\cal D}_q\partial_\tau,\qquad
C_i\bigl(D_\xi^{i-2}{\cal D}_q+2{\cal D}_\xi^{i-3}\partial_\tau\bigr).
\]
By Lemma~\ref{L:rel}, the operator ${\cal D}_\xi^{i-3}{\cal D}_q\partial_\tau$ belongs
to~$\mathcal{N}$ if and only if $i\geq 4$. The operator
${\cal D}_\xi^{i-2}{\cal D}_q+2{\cal D}_\xi^{i-3}\partial_\tau$ does not belong to~$\mathcal{N}$
for $i=3$; for $i=4$, it is the generator
$D_\xi^2D_q+2D_\xi\partial_\tau$ of~$\mathcal{N}$; for $i\geq 5$, both its
summands belong to~$\mathcal{N}$. Hence, the operator \eqref{oddB} is relative
if and only if $C_3=0$.

For $k=5$, the only summand in \eqref{oddB} is the one with $i=3$, so there
are no nonzero relative operators. Let $k\geq 6$. For $a=2$, the
recurrence \eqref{oddB-rel} reads
\[
-(i-2)(i-3)\,C_{i+1}+(k-i-2)(2\lambda-k+i+1)\,C_i=0\qquad
(3\leq i\leq k-3).
\]
For $i=3$, it does not involve $C_4$ and holds, since $C_3=0$; so $C_4$ is
arbitrary. For $i\geq 4$, it expresses $C_{i+1}$ through~$C_i$ as
in \eqref{JkB}, the denominator $(i-2)(i-3)$ being nonzero. Thus, for
every~$\lambda$, all coefficients are proportional to~$C_4$, and the space of
relative operators is one-dimensional.

For $k=6$, only the summand with $i=4$ is present, which gives $J_6^B$. For
$k=7$, formula \eqref{JkB} gives $C_5=\lambda-1$, and the summands
with $i=4$ and $i=5$ give $J_7^B$.
\end{proof}

\sssbegin{Proposition}\label{P:oddB}
The operator $J_k^B$ satisfies the cocycle condition \eqref{coc-odd}

\textup{1)} if and only if $\nu=\frac12$, for $k=6$ \textup{(}and
every~$\lambda$\textup{)};

\textup{2)} if and only if $(\lambda,\nu)=(0,0)$ or $(3,\frac12)$,
for $k=7$;

\textup{3)} for no $(\lambda,\nu)$ if $k\geq 8$.

\noindent By Lemma~\ref{L:cob}, each of these cocycles represents a nonzero
cohomology class.
\end{Proposition}
\begin{proof}
Let $k\geq 6$ and $J:=J_k^B$. Set
\[
h:=\xi\tau q,\qquad c:=(-1)^k(k-6)!,\qquad
T_i:={\cal D}_\xi^{i-2}{\cal D}_q+2{\cal D}_\xi^{i-3}\partial_\tau ,
\]
so that $T_4=B_3$ and, by \eqref{oddB} with $a=2$ and Lemma~\ref{L:relB},
\begin{equation}\label{JB-form}
J=\sum_{4\leq i\leq k-2}C_i\Bigl({\cal D}_\xi^{i-3}{\cal D}_q\partial_\tau\otimes
{\cal D}_\xi^{k-i-2}\widetilde B_2+T_i\otimes {\cal D}_\xi^{k-i-2}{\cal D}_q\partial_\tau\Bigr),
\qquad C_4=1.
\end{equation}
Both $f$ and $g$ in the triples below are even, so the cocycle
condition \eqref{coc-odd} reads
\begin{equation}\label{coc-ee}
L_{M_f}\bigl(J(g,\varphi)\bigr)+J(g,L_{M_f}\varphi)
+L_{M_g}\bigl(J(f,\varphi)\bigr)+J(f,L_{M_g}\varphi)+J(\{f,g\},\varphi)=0.
\end{equation} 

\emph{Step 1: the operators $J(q^3,\cdot)$ and $J(h,\cdot)$.}
Since $D_q(q^3)=\partial_\tau(q^3)=0$, every first factor
in \eqref{JB-form} annihilates~$q^3$; hence, $J(q^3,\cdot)=0$. Further,
\[
{\cal D}_q\partial_\tau(h)=-q,\qquad {\cal D}_\xi {\cal D}_q\partial_\tau(h)=1,\qquad
T_4(h)=-2\xi,\qquad T_5(h)=0,
\]
so ${\cal D}_\xi^{i-3}{\cal D}_q\partial_\tau(h)=0$ and $T_i(h)={\cal D}_\xi^{i-5}T_5(h)=0$
for $i\geq 5$. Hence, only the summand with $i=4$ contributes
to $J(h,\cdot)$, and
\begin{equation}\label{Jh}
J(h,\varphi)={\cal D}_\xi^{k-6}\widetilde B_2\,\varphi
-2\xi\,{\cal D}_\xi^{k-6}{\cal D}_q\partial_\tau\,\varphi .
\end{equation}
The operator ${\cal D}_q\partial_\tau$ annihilates $q^n$, $\xi q^n$
and $\tau q^n$, whereas ${\cal D}_q\partial_\tau(\xi\tau q^n)=-q^n$, and
\[
\widetilde B_2(\xi q^n)=-n\,q^{n-1},\qquad
\widetilde B_2(\tau q^n)=(2\lambda-n-1)\,q^n,\qquad
\widetilde B_2(\xi\tau q^n)=(n+2-2\lambda)\,\xi q^n-n\,\tau q^{n-1}.
\]
Besides, ${\cal D}_\xi^{n}(q^n)=(-1)^nn!$, ${\cal D}_\xi^{n}(\xi q^n)=(-1)^nn!\,\xi$,
and ${\cal D}_\xi^{n}(\tau q^{n-1})=-(-1)^nn!\,\xi$. Substituting these values
into \eqref{Jh}, we get
\begin{equation}\label{Jh-val}
\begin{gathered}
J(h,q^{k-6})=J(h,\xi q^{k-6})=J(h,\xi\tau q^{k-8})=0,\qquad
J(h,\xi q^{k-5})=-(k-5)\,c,\\
J(h,\tau q^{k-6})=(2\lambda-k+5)\,c,\qquad
J(h,\xi\tau q^{k-6})=2(k-4-\lambda)\,c\,\xi.
\end{gathered}
\end{equation}

\emph{Step 2: the triples $(h,h,\varphi)$.}
The action on $\mathcal{F}_{\lambda,\nu}$ gives 
\[
L_{M_h}=-\xi\tau\partial_\xi-\tau q\,\partial_q+\xi q^2\partial_q
-2\lambda\,\xi q+2\nu(\xi q-\tau);
\]
in particular, $\{h,h\}=L_{M_h}(h)=0$ for $(\lambda,\nu)=(1,0)$. Hence,
for $f=g=h$, the left-hand side of \eqref{coc-ee} is equal to
$2L_{M_h}\bigl(J(h,\varphi)\bigr)+2J(h,L_{M_h}\varphi)$.

For $\varphi=q^{k-6}$, we have $J(h,\varphi)=0$ and
\[
L_{M_h}\varphi=(k-6-2\lambda+2\nu)\,\xi q^{k-5}-(k-6+2\nu)\,\tau q^{k-6},
\]
so by \eqref{Jh-val} the left-hand side of \eqref{coc-ee} is equal to
\begin{equation}\label{B-c1}
2c\bigl(-(k-5)(k-6-2\lambda+2\nu)-(k-6+2\nu)(2\lambda-k+5)\bigr)
=-4c\,\lambda(2\nu-1).
\end{equation}

For $\varphi=\xi q^{k-6}$, we have $J(h,\varphi)=0$ and
$L_{M_h}\varphi=(k-7+2\nu)\,\xi\tau q^{k-6}$,
so by \eqref{Jh-val} the left-hand side of \eqref{coc-ee} is equal to
\begin{equation}\label{B-c2}
4c\,(k-7+2\nu)(k-4-\lambda)\,\xi=-4c\,(\lambda-k+4)(2\nu+k-7)\,\xi.
\end{equation}

\emph{Step 3: the triple $(q^3,h,\xi\tau q^{k-8})$, where $k\geq 8$.}
Let $f=q^3$, $g=h$ and $\varphi=\xi\tau q^{k-8}$.
Since $L_{M_f}=-q^3\partial_\tau-3q^2\partial_\xi$, we have
\[
\{f,h\}=L_{M_f}(h)=\xi q^4-3\tau q^3,\qquad
L_{M_f}\varphi=\xi q^{k-5}-3\tau q^{k-6}.
\]
Since $J(f,\cdot)=0$ and $J(h,\varphi)=0$, the left-hand side
of \eqref{coc-ee} is equal to $J(h,L_{M_f}\varphi)+J(\{f,h\},\varphi)$.
By \eqref{Jh-val},
\[
J(h,L_{M_f}\varphi)=-(k-5)\,c-3(2\lambda-k+5)\,c.
\]
To compute $J(\{f,h\},\varphi)$, observe that in \eqref{JB-form}:
\begin{itemize}
\item  the first factors ${\cal D}_\xi^{i-3}{\cal D}_q\partial_\tau$
annihilate $\{f,h\}$;
\item $T_i(\{f,h\})=0$ for $i\geq 7$;
\item ${\cal D}_\xi^{k-i-2}{\cal D}_q\partial_\tau(\varphi)
=-{\cal D}_\xi^{k-i-2}(q^{k-8})=0$ for $i\leq 5$.
\end{itemize}
So only the summand $C_6\,T_6\otimes {\cal D}_\xi^{k-8}{\cal D}_q\partial_\tau$
contributes. We have
\[
T_6(\xi q^4)={\cal D}_\xi^4(q^4)=24,\qquad
T_6(\tau q^3)=D_\xi^4(q^4)+2{\cal D}_\xi^3(q^3)=12,
\]
so $T_6(\{f,h\})=-12$;
besides, ${\cal D}_\xi^{k-8}{\cal D}_q\partial_\tau(\varphi)=-(-1)^k(k-8)!$, and
by \eqref{JkB},
\[
C_5=\tfrac12(k-6)(2\lambda-k+5),\qquad
C_6=\tfrac{1}{12}(k-6)(k-7)(2\lambda-k+5)(2\lambda-k+6).
\]
Therefore, $J(\{f,h\},\varphi)=12\,C_6\,(-1)^k(k-8)!
=c\,(2\lambda-k+5)(2\lambda-k+6)$, and the left-hand side
of \eqref{coc-ee} is equal to
\begin{equation}\label{B-c3}
c\bigl(-(k-5)-3(2\lambda-k+5)+(2\lambda-k+5)(2\lambda-k+6)\bigr)
=c\bigl((2\lambda-k+4)^2-(k-4)\bigr).
\end{equation}

\emph{Step 4: conclusion.}  For a cocycle, expressions \eqref{B-c1}
and \eqref{B-c2} vanish, i.e.,
\[
\lambda(2\nu-1)=0\qquad\text{and}\qquad(\lambda-k+4)(2\nu+k-7)=0.
\]
If $k=6$, the second equation reads $(\lambda-2)(2\nu-1)=0$, and the two
equations are equivalent to $\nu=\frac12$.

If $k\geq 7$, the two equations have exactly two solutions:
\[
(\lambda,\nu)=\bigl(0,\tfrac{7-k}{2}\bigr)\qquad\text{and}\qquad
(\lambda,\nu)=\bigl(k-4,\tfrac12\bigr).
\]
Indeed, if $\lambda=0$, the second equation gives $\nu=\frac{7-k}{2}$,
since $k\neq 4$; if $\nu=\frac12$, it gives $\lambda=k-4$, since $k\neq 6$.

For $k=7$, these are the pairs $(0,0)$ and $(3,\frac12)$. For $k\geq 8$,
expression \eqref{B-c3} is equal to $c\,(k-4)(k-5)\neq 0$ at both
solutions, which proves~3).

Conversely, for $k=6$ and $\nu=\frac12$, and for $k=7$ and
$(\lambda,\nu)=(0,0)$ or $(3,\frac12)$, the cocycle condition is verified by
direct computation, see Lemma~\ref{L:finite}. For $k=6$, every component of the cocycle condition is a polynomial
in~$\lambda$ of degree at most~$2$, so it suffices to verify it for three
values of~$\lambda$.
\end{proof}
\subsection{Even Type B: odd cohomology}\label{SS:evB}
The target of an operator of degree~$k$
is $\mathcal{F}_{\lambda-k+3,\ \nu+\frac{k-4}{2}}$; the cocycle condition
is \eqref{coc-even}. By Lemma~\ref{L:cob}, the coboundaries are
$J_{d\widetilde B_2}$ for $k=4$ and $J_{dB_{k-2}}$
for $\lambda=\frac{k-3}{2}$.
\sssbegin{Lemma}\label{L:relE}
\textup{1)} For $k\leq 3$, there are no nonzero relative even operators.

\textup{2)} For $k=4$ and every~$\lambda$, they form a one-dimensional space
spanned by
\[
J_4:=B_3\otimes {\cal D}_q+2\lambda\,{\cal D}_\xi {\cal D}_q\partial_\tau\otimes 1,\qquad
\text{where } B_3={\cal D}_\xi^2{\cal D}_q+2{\cal D}_\xi\partial_\tau .
\]

\textup{3)} Let $k\geq 5$. The relative even operators are the operators
\eqref{evB} with
\begin{equation}\label{relE}
A_0=A_1=B_0=B_1=C_0=D_0=F_0=E_0=E_1=E_2=0,\qquad C_1=2A_2,\qquad F_1=2B_2 .
\end{equation}
Every such operator is determined by $\alpha:=A_2$ and $\beta:=B_2$; its
coefficients are polynomials in~$\lambda$ and linear in $\alpha$, $\beta$.
In particular, for $\gamma:=2\lambda\alpha-\beta$, we have
\begin{equation}\label{lowcoef}
\begin{gathered}
D_1=\gamma,\qquad E_3=-\tfrac{k-5}{3}\bigl((k-4)\alpha-\beta\bigr),\qquad
A_3=E_3+\tfrac{k-4}{2}\,\gamma,\qquad C_2=E_3+2A_3,\\
D_2=-\tfrac{(k-4)(k-2\lambda-5)}{2}\,\gamma,\qquad
B_3=2\lambda A_3-D_2,\qquad F_2=-(k-5)(k-2\lambda-4)\,\beta .
\end{gathered}
\end{equation}
\end{Lemma}

\begin{proof}
Conditions \eqref{relE} are those of Lemma~\ref{L:rel}; for $k\leq 4$, the
statement follows from them and the invariance. Let $k\geq 5$. By
\eqref{evB-tx} with $a=2$, we have $D_1=2\lambda A_2-B_2$. For $i\geq 2$,
relations \eqref{evB-tx} and the first three relations \eqref{evB-q2}
express $E_{i+1}$, $A_{i+1}$, $C_i$, $D_i$, $B_{i+1}$, $F_i$ through the
coefficients with smaller indices, the only divisions being
by $i+1$ and $i(i-1)$; for $i=2$, this gives \eqref{lowcoef}. 
\end{proof}

For $k=5$ and $k=6$, the relative operators form a two-dimensional space for
every~$\lambda$. For $k=5$, a basis is
\[
\begin{aligned}
J_5^{(1)}:={}&B_3\otimes\widetilde B_2,\\
J_5^{(2)}:={}&{\cal D}_\xi^3{\cal D}_q\otimes {\cal D}_q-2{\cal D}_\xi^2{\cal D}_q\otimes\partial_\tau
+2{\cal D}_\xi^2\partial_\tau\otimes {\cal D}_q+2{\cal D}_\xi {\cal D}_q\partial_\tau\otimes D_\xi
+2\lambda\,{\cal D}_\xi^2{\cal D}_q\partial_\tau\otimes 1\\
&-4{\cal D}_\xi\partial_\tau\otimes
\partial_\tau,
\end{aligned}
\]
for which $(\alpha,\beta)=(1,2\lambda)$ and $(0,-2)$, respectively. For
$k=6$, let $J_6^{(1)}$ and $J_6^{(2)}$ be the operators
with $(\alpha,\beta)=(1,0)$ and $(0,1)$; the nonzero coefficients
of $\alpha J_6^{(1)}+\beta J_6^{(2)}$ are
\[
\renewcommand{\arraystretch}{1.25}
\begin{array}{lll}
A_2=\alpha, & A_3=\gamma-\tfrac13(2\alpha-\beta), &
A_4=\tfrac16(2\lambda-1)\gamma,\\
B_2=\beta, & B_3=\tfrac13\bigl(\gamma+2(\lambda-1)\beta\bigr), &
E_3=-\tfrac13(2\alpha-\beta),\\
C_1=2\alpha, & C_2=2\gamma-2\alpha+\beta, & C_3=\tfrac13(2\lambda-1)\gamma,\\
D_1=\gamma, & D_2=(2\lambda-1)\gamma, & D_3=\tfrac13\lambda(2\lambda-1)\gamma,\\
F_1=2\beta, & F_2=2(\lambda-1)\beta. &
\end{array}
\]
We have then
\[
\begin{aligned}
J_6^{(1)}:={}&B_3\otimes{\cal D}_\xi^2{\cal D}_q
+\tfrac{2(3\lambda-1)}{3}\,{\cal D}_\xi^3{\cal D}_q\otimes{\cal D}_\xi{\cal D}_q
+\tfrac{\lambda(2\lambda-1)}{3}\,{\cal D}_\xi^4{\cal D}_q\otimes{\cal D}_q
+\tfrac{2\lambda}{3}\,{\cal D}_\xi^3{\cal D}_q\otimes\partial_\tau\\
&+2(2\lambda-1)\,{\cal D}_\xi^2\partial_\tau\otimes{\cal D}_\xi{\cal D}_q
+\tfrac{2\lambda(2\lambda-1)}{3}\,{\cal D}_\xi^3\partial_\tau\otimes{\cal D}_q
-\tfrac{2}{3}\,{\cal D}_\xi^3\otimes{\cal D}_q\partial_\tau\\
&+2\lambda\,{\cal D}_\xi{\cal D}_q\partial_\tau\otimes{\cal D}_\xi^2
+2\lambda(2\lambda-1)\,{\cal D}_\xi^2{\cal D}_q\partial_\tau\otimes{\cal D}_\xi
+\tfrac{2\lambda^2(2\lambda-1)}{3}\,{\cal D}_\xi^3{\cal D}_q\partial_\tau\otimes 1,
\\[2mm]
J_6^{(2)}:={}&B_3\otimes{\cal D}_\xi\partial_\tau
-\tfrac{2}{3}\,{\cal D}_\xi^3{\cal D}_q\otimes{\cal D}_\xi{\cal D}_q
-\tfrac{2\lambda-1}{6}\,{\cal D}_\xi^4{\cal D}_q\otimes{\cal D}_q
+\tfrac{2\lambda-3}{3}\,{\cal D}_\xi^3{\cal D}_q\otimes\partial_\tau\\
&-{\cal D}_\xi^2\partial_\tau\otimes{\cal D}_\xi{\cal D}_q
-\tfrac{2\lambda-1}{3}\,{\cal D}_\xi^3\partial_\tau\otimes{\cal D}_q
+\tfrac{1}{3}\,{\cal D}_\xi^3\otimes{\cal D}_q\partial_\tau
+2(\lambda-1)\,{\cal D}_\xi^2\partial_\tau\otimes\partial_\tau\\
&-{\cal D}_\xi{\cal D}_q\partial_\tau\otimes{\cal D}_\xi^2
-(2\lambda-1)\,{\cal D}_\xi^2{\cal D}_q\partial_\tau\otimes{\cal D}_\xi
-\tfrac{\lambda(2\lambda-1)}{3}\,{\cal D}_\xi^3{\cal D}_q\partial_\tau\otimes 1 .
\end{aligned}
\]
\sssbegin{Proposition}\label{P:evB}
Let $Z_k$ be the space of relative even cocycles of degree~$k$
for given $(\lambda,\nu)$, and let $H(k)$ be its quotient modulo the
coboundaries.

\textup{1)} $k=4$. The operator $J_4$ is a cocycle for all $(\lambda,\nu)$,
and $J_{d\widetilde B_2}=(2\nu-1)J_4$. Hence, $\dim H(4)=1$
if $\nu=\frac12$, and $H(4)=0$ otherwise.

\textup{2)} $k=5$. The operator $\alpha J_5^{(1)}+\beta J_5^{(2)}$, where $a,b\in\mathbb{C}$, is a
cocycle if and only if
\begin{equation}\label{c5}
\lambda(2\nu-1)\,\alpha+(\lambda-4\nu)\,\beta=0 .
\end{equation}
For $\lambda=1$, we have
$J_{dB_3}=(4\nu-1)J_5^{(1)}+(2\nu-1)J_5^{(2)}\neq 0$. Hence,
$\dim H(5)=2$ if $(\lambda,\nu)=(0,0)$ or $(2,\frac12)$; $H(5)=0$
if $\lambda=1$; and $\dim H(5)=1$ otherwise.

\textup{3)} $k=6$. We have $Z_6\neq 0$ if and only
if $(2\lambda-3)(2\nu-1)(2\nu+1)=0$, and then $\dim Z_6=1$:
\[
Z_6=\begin{cases}
\mathbb{C}\bigl(J_6^{(1)}+2\lambda J_6^{(2)}\bigr)&\text{if }\nu=\frac12,\\
\mathbb{C}\bigl(J_6^{(1)}+2(\lambda-1)J_6^{(2)}\bigr)&\text{if }\nu=-\frac12,\\
\mathbb{C}\bigl(2\nu J_6^{(1)}+(1+4\nu)J_6^{(2)}\bigr)&\text{if }
\lambda=\frac32 .
\end{cases}
\]
For $\lambda=\frac32$, we have
$J_{dB_4}=-3\bigl(2\nu J_6^{(1)}+(1+4\nu)J_6^{(2)}\bigr)$. Hence,
$\dim H(6)=1$ if $\nu=\pm\frac12$ and $\lambda\neq\frac32$, and $H(6)=0$
otherwise.

\textup{4)} $k\geq 7$. We have $Z_k\neq 0$ if and only
if $\lambda=\frac{k-3}{2}$, and then $Z_k=\mathbb{C}\,J_{dB_{k-2}}$.
Hence, $H(k)=0$.
\end{Proposition}
\begin{proof}[Proof of items \textup{1)--3)}]
Direct computation, see Lemma~\ref{L:finite}. For $k=5$, all components of
the cocycle condition are multiples of \eqref{c5}; e.g., \eqref{c5} is the
component for $f=\xi q^2$, $g=\xi\tau q$, $\varphi=1$. For $k=6$, two of the
components are
\[
\begin{aligned}
\bigl(2+4\lambda(\lambda-2)-4\nu\bigr)\alpha
+\bigl(3-2\lambda+2\nu\bigr)\beta&=0,\\
\bigl(5-10\nu+4\lambda(\lambda-2+3\nu)\bigr)\alpha
+\bigl(3-2\lambda-4\nu\bigr)\beta&=0,
\end{aligned}
\]
with determinant $-3(2\lambda-3)(2\nu-1)(2\nu+1)$; on each of the three
lines, all components are proportional to one nonzero equation, whose
solution is given above. The operators $J_{dB}$ are computed by
formula~\eqref{JdB}. 
\end{proof}
\begin{proof}[Proof of item \textup{4)}]
Let $k\geq 7$, and let $J$ be the relative operator with
parameters $(\alpha,\beta)$. We have to prove that the cocycle condition
implies $\alpha=\beta=0$ unless $\lambda=\frac{k-3}{2}$, and that
for $\lambda=\frac{k-3}{2}$ the cocycles form a one-dimensional space spanned
by $J_{dB_{k-2}}$. To this end, we compute four components of the cocycle
condition; each of them is a linear equation in $\alpha$ and~$\beta$. Set
\[
h:=\xi\tau q,\;  c:=(-1)^k(k-6)!,\; \gamma:=2\lambda\alpha-\beta,\;
e:=(k-4)\alpha-\beta,\quad m:=k-2\lambda,\quad t:=k-4\lambda-4\nu,
\]
and $U_j:={\cal D}_\xi^{j}{\cal D}_q$, $V_j:={\cal D}_\xi^{j}\partial_\tau$,
$W_j:={\cal D}_\xi^{j}{\cal D}_q\partial_\tau$.

\emph{Step 0: the coefficients.} By \eqref{relE}, we have
$E_3=-\frac{k-5}{3}\,e$, \ $A_3=E_3+\frac{k-4}{2}\gamma$,
\ $D_2=-\frac{(k-4)(m-5)}{2}\gamma$ and $B_3=2\lambda A_3-D_2$.
Relations \eqref{evB} and \eqref{evB-tx} with $a=2$ give, successively,
\[
\begin{gathered}
4E_4=(k-6)B_3-(k-5)(k-6)A_3,\qquad 6A_4=3E_4+(k-5)D_2,\qquad
C_3=E_4+2A_4,\\
6D_3=6\lambda(4A_4-C_3)-(k-5)(k-6)D_2,\qquad B_4=2\lambda A_4-D_3,\qquad
F_3=2\lambda C_3-2D_3 .
\end{gathered}
\]
Hence,
\begin{equation}\label{coef4}
\begin{aligned}
E_4&=\tfrac{(k-6)(k-5)(m-5)}{12}\,e,&
D_3&=\tfrac{(k-5)(k-4)(m-5)(m-6)}{12}\,\gamma,\\
A_4&=\tfrac{(k-5)(m-5)}{24}\bigl((k-6)e-2(k-4)\gamma\bigr),&
C_3&=\tfrac{(k-5)(m-5)}{6}\bigl((k-6)e-(k-4)\gamma\bigr),
\end{aligned}
\end{equation}
and therefore
\begin{equation}\label{comb}
\begin{aligned}
48A_4-18C_3&=-(k-5)(m-5)\bigl((k-6)e+(k-4)\gamma\bigr),\\
48B_4-18F_3&=-(k-6)(k-5)(m-5)\bigl(2\lambda e+(k-4)\gamma\bigr).
\end{aligned}
\end{equation}

\emph{Step 1: the operators $J(f,\cdot)$.} We have
\begin{equation}\label{UVW}
\begin{gathered}
U_j(\xi q^n)=U_j(\tau q^{n-1})=V_j(\tau q^n)=-W_j(\xi\tau q^n)
={\cal D}_\xi^{j}(q^n),\qquad V_j(\xi q^n)=0,\\
W_j(q^n)=W_j(\xi q^n)=W_j(\tau q^n)=0,\qquad {\cal D}_\xi^{n}(q^n)=(-1)^nn!;
\end{gathered}
\end{equation}
in particular, ${\cal D}_\xi^{k-6}(q^{k-6})=c$,
\ ${\cal D}_\xi^{k-7}(q^{k-7})=-\frac{c}{k-6}$,
\ ${\cal D}_\xi^{k-5}(q^{k-5})=-(k-5)c$ and ${\cal D}_\xi^{k-4}(q^{k-4})=(k-4)(k-5)c$.

By \eqref{B-c3}, the first factors of~$J$ are $B_3$ \textup{(}with the second
factors $\alpha U_{k-4}+\beta V_{k-5}$\textup{)} and the monomials
${\cal D}_\xi^{i}{\cal D}_q$, ${\cal D}_\xi^{i}$ with $i\geq 3$, \ ${\cal D}_\xi^{i}\partial_\tau$
with $i\geq 2$, \ ${\cal D}_\xi^{i}{\cal D}_q\partial_\tau$ with $i\geq 1$.
Since ${\cal D}_\xi^3(q^3)=-6$, \ ${\cal D}_\xi^3(q^4)=-24q$, \ ${\cal D}_\xi^4(q^4)=24$,
\ $B_3(\xi q^2)=2$, \ $B_3(h)=-2\xi$ and ${\cal D}_\xi {\cal D}_q\partial_\tau(h)=1$,
whereas all the other first factors annihilate these functions, we get
\begin{equation}\label{Jlist}
\begin{aligned}
J(q^3,\cdot)&=-6E_3\,W_{k-6},\qquad
J(q^4,\cdot)=-24q\,E_3\,W_{k-6}+24E_4\,W_{k-7},\\
J(\xi q^2,\cdot)&=-2\bigl(\alpha U_{k-4}+\beta V_{k-5}\bigr),\\
J(h,\cdot)&=\gamma\,D_\xi^{k-4}-2\xi\bigl(\alpha U_{k-4}+\beta V_{k-5}\bigr).
\end{aligned}
\end{equation}

Let $w:=\xi q^4-3\tau q^3$. The operators ${\cal D}_\xi^{i}{\cal D}_q$ send both
$\xi q^4$ and $\tau q^3$ to ${\cal D}_\xi^{i}(q^4)$; the operators
${\cal D}_\xi^{i}\partial_\tau$ send $\tau q^3$ to ${\cal D}_\xi^{i}(q^3)$ and
annihilate $\xi q^4$; the operators ${\cal D}_\xi^{i}{\cal D}_q\partial_\tau$ annihilate
both. Hence, if $W_j(\varphi)=0$ for all~$j$, then
\begin{equation}\label{Jw}
J(w,\varphi)=2\sum_{2\leq i\leq 4}{\cal D}_\xi^{i}(q^4)\bigl(A_iU_{k-i-2}
+B_iV_{k-i-3}\bigr)\varphi
+3\sum_{1\leq i\leq 3}{\cal D}_\xi^{i}(q^3)\bigl(C_iU_{k-i-3}
+F_iV_{k-i-4}\bigr)\varphi .
\end{equation}

On $\mathcal{F}_{\lambda,\nu}$, we have
\[
\begin{aligned}
L_{M_{q^3}}&=-q^3\partial_\tau-3q^2\partial_\xi,\qquad
L_{M_{\xi q^2}}=-\xi q^2\partial_\tau-2q\xi\partial_\xi+q^2\partial_q+4\nu q,\\
L_{M_h}&=-\xi\tau\partial_\xi-\tau q\,\partial_q+\xi q^2\partial_q
-2\lambda\,\xi q+2\nu(\xi q-\tau);
\end{aligned}
\]
in particular, $\{q^3,\xi q^2\}=-3q^4$, \ $\{h,q^3\}=w$ and $\{h,h\}=0$.
The cocycle condition reads
\begin{align}
L_{M_f}J(g,\varphi)-J(g,L_{M_f}\varphi)+L_{M_g}J(f,\varphi)
-J(f,L_{M_g}\varphi)-J(\{f,g\},\varphi)&=0
&&\text{if } p(f)=p(g)=\bar 0,\label{ee}\\
L_{M_f}J(g,\varphi)+J(g,L_{M_f}\varphi)-L_{M_g}J(f,\varphi)
+J(f,L_{M_g}\varphi)-J(\{f,g\},\varphi)&=0
&&\text{if } p(f)=\bar 0,\ p(g)=\bar 1.\label{eo}
\end{align}

\emph{Step 2: the equation \textup{(X)}.} Let $f=q^3$, $g=\xi q^2$,
$\varphi=\xi\tau q^{k-7}$. By \eqref{Jlist} and \eqref{UVW}, we have
$J(f,\varphi)=J(g,\varphi)=0$. Further,
\[
L_{M_f}\varphi=\xi q^{k-4}-3\tau q^{k-5},\qquad
L_{M_g}\varphi=(k-9+4\nu)\,\xi\tau q^{k-6},
\]
and
\[
J(g,L_{M_f}\varphi)=(k-5)c\bigl(4(k-4)\alpha-6\beta\bigr),\qquad
J(f,\xi\tau q^{k-6})=6E_3\,c,\qquad
J(q^4,\varphi)=\tfrac{24}{k-6}E_4\,c .
\]
Since $J(\{f,g\},\varphi)=-3J(q^4,\varphi)$, the left-hand side
of \eqref{eo} is equal to
\[
(k-5)c\Bigl(4(k-4)\alpha-6\beta+\bigl(6(m-5)-2(k-9+4\nu)\bigr)e\Bigr)
=2(k-5)c\Bigl((k-4)(m+t-4)\,\alpha-(m+t-3)\,\beta\Bigr).
\]
We label this equation as
\begin{gather}
(k-4)(m+t-4)\,\alpha-(m+t-3)\,\beta=0.\tag{X}
\end{gather}

\emph{Step 3: the equations $(\mathrm{Y}_1)$ and $(\mathrm{Y}_2)$.}
Let $f=h$ and $g=q^3$. For $\varphi=\tau q^{k-7}$ and
for $\varphi=\xi q^{k-6}$, we have $J(q^3,\varphi)=J(h,\varphi)=0$, so the
left-hand side of \eqref{ee} is equal
to $-J(q^3,L_{M_h}\varphi)-J(h,L_{M_{q^3}}\varphi)-J(w,\varphi)$; besides,
$J(q^3,\xi\tau q^{k-6})=6E_3\,c$
and $J(h,q^{k-4})=(k-4)(k-5)c\,\gamma$.

Let $\varphi=\tau q^{k-7}$. Then,
$L_{M_h}\varphi=(m-7+2\nu)\,\xi\tau q^{k-6}$
and $L_{M_{q^3}}\varphi=-q^{k-4}$. In formula \eqref{Jw}, only the summands
with $A_4$, $B_4$, $C_3$, $F_3$ do not vanish, and by \eqref{comb},
\[
J(w,\varphi)=c\Bigl(48A_4-18C_3-\tfrac{1}{k-6}\bigl(48B_4-18F_3\bigr)\Bigr)
=-(k-5)(m-5)(m-6)\,c\,e .
\]
Hence, the left-hand side of \eqref{ee} is equal to
\[
(k-5)c\Bigl(\bigl(2(m-7+2\nu)+(m-5)(m-6)\bigr)e+(k-4)\gamma\Bigr)
=(k-5)c\Bigl((k-4)\bigl((m-4)^2-t\bigr)\alpha
-\bigl((m-4)(m-3)-t\bigr)\beta\Bigr).
\]
We label this equation as 
\begin{gather}
(k-4)\bigl((m-4)^2-t\bigr)\alpha-\bigl((m-4)(m-3)-t\bigr)\beta=0,
\tag{$\mathrm{Y}_1$}
\end{gather}

Let $\varphi=\xi q^{k-6}$. Then,
$L_{M_h}\varphi=(k-7+2\nu)\,\xi\tau q^{k-6}$
and $L_{M_{q^3}}\varphi=-3q^{k-4}$. In formula \eqref{Jw}, only the summands
with $A_4$ and $C_3$ do not vanish, and by \eqref{comb},
\[
J(w,\varphi)=c\,(48A_4-18C_3)
=-(k-5)(m-5)\,c\,\bigl((k-6)e+(k-4)\gamma\bigr).
\]
Hence, the left-hand side of \eqref{ee} is equal to
\[
\begin{aligned}
&(k-5)c\Bigl(\bigl(2(k-7+2\nu)+(m-5)(k-6)\bigr)e+(k-4)(m-2)\gamma\Bigr)\\
&\quad=(k-5)c\Bigl((k-4)\bigl((m-4)(2k-m-4)+2(k-m)-t\bigr)\alpha
-\bigl(2(k-4)(m-3)-t\bigr)\beta\Bigr).
\end{aligned}
\]
We label this equation as
\begin{gather}
(k-4)\bigl((m-4)(2k-m-4)+2(k-m)-t\bigr)\alpha
-\bigl(2(k-4)(m-3)-t\bigr)\beta=0,\tag{$\mathrm{Y}_2$}
\end{gather}
\emph{Step 4: the equation \textup{(S)}.} Let $f=g=h$
and $\varphi=q^{k-5}$. Then, $J(h,\varphi)=0$ and $\{h,h\}=0$, so the
left-hand side of \eqref{ee} is equal to $-2J(h,L_{M_h}\varphi)$, where
\[
L_{M_h}\varphi=(k-5-2\lambda+2\nu)\,\xi q^{k-4}-(k-5+2\nu)\,\tau q^{k-5}.
\]
By \eqref{Jlist}, $J(h,\xi q^{k-4})=(k-4)(k-5)c\,(\gamma-2\alpha)\,\xi$
and $J(h,\tau q^{k-5})=-(k-5)c\bigl((k-4)(\gamma+2\alpha)-2\beta\bigr)\xi$.
Therefore, the left-hand side of \eqref{ee} is equal to
\[
-4(k-5)c\Bigl(2\lambda(k-4)(k-\lambda+2\nu-4)\,\alpha
+\bigl(\lambda(k-4)-(k-5+2\nu)(k-3)\bigr)\beta\Bigr)\xi .
\]
We label this equation as
\begin{gather}
2\lambda(k-4)(k-\lambda+2\nu-4)\,\alpha
+\bigl(\lambda(k-4)-(k-5+2\nu)(k-3)\bigr)\beta=0.\tag{S}
\end{gather}

\emph{Step 5: elimination.} Thus, for a cocycle we have
\begin{align}
(k-4)(m+t-4)\,\alpha-(m+t-3)\,\beta&=0,\tag{X}\\
(k-4)\bigl((m-4)^2-t\bigr)\alpha-\bigl((m-4)(m-3)-t\bigr)\beta&=0,
\tag{$\mathrm{Y}_1$}\\
(k-4)\bigl((m-4)(2k-m-4)+2(k-m)-t\bigr)\alpha
-\bigl(2(k-4)(m-3)-t\bigr)\beta&=0,\tag{$\mathrm{Y}_2$}\\
2\lambda(k-4)(k-\lambda+2\nu-4)\,\alpha
+\bigl(\lambda(k-4)-(k-5+2\nu)(k-3)\bigr)\beta&=0.\tag{S}
\end{align}
The determinant of the system \textup{(X)}, $(\mathrm{Y}_1)$ is equal to
\[
(k-4)\Bigl(-(m+t-4)\bigl((m-4)(m-3)-t\bigr)
+(m+t-3)\bigl((m-4)^2-t\bigr)\Bigr)=-(k-4)(m-3)\,t .
\]

\emph{The case $\lambda\neq\frac{k-3}{2}$}, i.e., $m\neq 3$. Let
$(\alpha,\beta)\neq 0$. Then, $t=0$, and \textup{(X)} reads
$(k-4)(m-4)\alpha=(m-3)\beta$; so we may assume that
\[
\alpha=m-3,\qquad \beta=(k-4)(m-4).
\]
For $t=0$, i.e., $2\lambda=k-m$ and $4\nu=2m-k$, the left-hand sides
of $(\mathrm{Y}_2)$ and \textup{(S)} are equal to
\[
(k-4)(m-3)\bigl(2k-m^2+6m-16\bigr)\qquad\text{and}\qquad
\tfrac12(k-4)(m-3)\bigl(4k-3m^2+18m-40\bigr),
\]
respectively. If both vanish, then so does
\[
3\bigl(2k-m^2+6m-16\bigr)-\bigl(4k-3m^2+18m-40\bigr)=2(k-4),
\]
which is false. Therefore, $\alpha=\beta=0$.

\emph{The case $\lambda=\frac{k-3}{2}$}, i.e., $m=3$. Then, \textup{(X)}
reads $(k-4)(t-1)\alpha=t\beta$; this is a nonzero equation, so
$\dim Z_k\leq 1$. On the other hand, $J_{dB_{k-2}}\in Z_k$ by
Lemma~\ref{L:cob}, and it is nonzero. Indeed, let $r:=k-2$ and $f:=\xi q^3$.
Since $B_r(\xi q^n)=(n)_{r-1}q^{n-r+1}$
and $B_r(\tau q^n)=(n)_{r-1}q^{n-r+2}$, we get
\[
(M_f\cdot B_r)(\tau q^{r-2})=3\,r!\,(1-2\nu)\,q^2,
\]
and for $\nu=\frac12$,
\[
(M_f\cdot B_r)(\tau q^{r-1})=-\tfrac16(r-1)!\,(r-2)(r-1)(r+6)\,q^3\neq 0 .
\]
Therefore, $Z_k=\mathbb{C}\,J_{dB_{k-2}}$.
\end{proof}

\textbf{Disclosures}. No conflict of interest. The data used to support the
findings of this study are included within the article. The authors acknowledge the use of artificial intelligence (AI) tools
 to assist with parts of the symbolic computations, algebraic
 simplifications, and mathematical exposition presented in this work.
 All AI-assisted outputs were critically reviewed and verified by
 the author, who take full responsibility for the correctness and integrity of the results.

\end{document}